\documentclass[11pt,a4paper]{amsart}
\usepackage[T1]{fontenc}
\usepackage{lmodern,amssymb}
\usepackage{enumitem}
\usepackage[hidelinks]{hyperref}
\hypersetup{
  pdftitle={A Dowker P-space of cardinality aleph-2 in ZFC},
  pdfauthor={Rodrigo Rey Carvalho and Vinicius de Oliveira Rodrigues}
}

\newtheorem{theorem}{Theorem}[section]
\newtheorem{lemma}[theorem]{Lemma}
\newtheorem{corollary}[theorem]{Corollary}
\newtheorem{proposition}[theorem]{Proposition}

\newtheorem*{claim}{Claim}
\newtheorem{maintheorem}{Theorem}

\theoremstyle{definition}
\newtheorem{definition}[theorem]{Definition}
\newtheorem*{problem}{Problem}

\DeclareMathOperator{\cf}{cf}

\DeclareMathOperator{\add}{add}
\DeclareMathOperator{\Osc}{Osc}
\DeclareMathOperator{\osc}{osc}
\DeclareMathOperator{\cl}{cl}
\newcommand{\N}{\mathcal N}
\newcommand{\J}{\mathcal J}
\newcommand{\M}{\mathcal M}
\newcommand{\T}{\mathbb T}
\newcommand{\restr}{\mathbin{\upharpoonright}}
\newcommand{\ZFC}{\mathsf{ZFC}}
\newcommand{\halt}{\mathsf{halt}}

\title[A Dowker $P$-space in $\ZFC$]
  {A Dowker \texorpdfstring{$P$}{P}-space of cardinality
   \texorpdfstring{$\aleph_2$}{aleph-2} in \texorpdfstring{$\ZFC$}{ZFC}}

\author[R. R. Carvalho]{Rodrigo Rey Carvalho}
\address{Institute of Mathematics, Statistics and Computer Science,
  University of S\~ao Paulo, Rua do Mat\~ao, 1010, 05508-090 S\~ao Paulo, SP, Brazil}
\email{rrc@ime.usp.br}

\author[V. de O. Rodrigues]{Vinicius de Oliveira Rodrigues}
\address{Institute of Mathematics, Statistics and Computer Science,
  University of S\~ao Paulo, Rua do Mat\~ao, 1010, 05508-090 S\~ao Paulo, SP, Brazil}
\email{vinior@ime.usp.br}


\begin{document}

\begin{abstract}
We construct, in $\ZFC$, a locally Lindel\"of Dowker $P$-space of cardinality
$\aleph_2$ and of character $\aleph_1$ which is collectionwise ultranormal.
This space admits a Baire probability measure with no Borel extension, answering a question of Fremlin.
We also construct, from the existence of an $\mathrm{HFD}_w$ matrix, a Dowker space of cardinality $\aleph_1$ which is collectionwise ultranormal. We show that the existence of an $\mathrm{HFD}_w$, and hence of such a space, follows from
$\add(\M)=\aleph_1$.
It also follows that the existence of a Dowker space of cardinality $\aleph_1$ is consistent with $\mathrm{MA}+\neg\mathrm{CH}$.
\end{abstract}

\maketitle

\section{Introduction}\label{sec:introduction}

The question of whether every normal Hausdorff topological space has a
normal product with the unit interval has its origins in Homotopy Theory.
Borsuk proved that if $f\colon X\to Y$ is continuous, where $X$ is a metrizable space and $Y$ is an absolute neighborhood retract, then for every closed set
$A\subseteq X$, every homotopy $h\colon A\times[0,1]\to Y$ starting at $f|_A$ extends
to a homotopy on $X$ starting at $f$ \cite{Borsuk1937}. By also assuming that $Y$ is separable and \v{C}ech-complete, Dowker extended
the theorem to \emph{binormal} spaces, those for which both $X$ and
$X\times[0,1]$ are normal \cite{DowkerHomotopy1956}. Dowker also
proved that a normal Hausdorff space $X$ is binormal if and only if it is
\emph{countably paracompact}, meaning that every countable open cover of
$X$ has a locally finite open refinement \cite[Theorem~4]{Dowker}.
A \emph{Dowker space} is a normal Hausdorff space that fails to be
countably paracompact.

The first ever example of a Dowker space, which had cardinality $\aleph_1$, is due to Mary Ellen Rudin, who constructed a Dowker space from a Suslin line in 1955 \cite{RudinSouslin}.
At that time, it was not known whether Suslin trees were consistent with $\ZFC$.
In 1971, she provided the first example in $\ZFC$
\cite{Rudin}, which has cardinality $(\aleph_\omega)^{\aleph_0}$.
The latter space is a $P$-space, meaning that any countable intersection
of open sets is open.

The surprising difficulty of constructing Dowker spaces originated a search for new examples.
In particular, since the existence of Suslin trees is independent of $\ZFC$, it was natural to ask whether there are Dowker spaces of cardinality $\aleph_1$ in $\ZFC$ alone.
A countable normal Hausdorff space
is paracompact, so the first possible cardinality of a Dowker space is
$\aleph_1$. Whether $\ZFC$ proves the existence of a Dowker space of that
size is Problem~8 in Hru\v{s}\'ak and Moore's list of twenty problems in
set-theoretic topology published in Open Problems in Topology II \cite{HrusakMoore}.

Juh\'asz, Kunen and Rudin constructed a Dowker space of cardinality
$\aleph_1$ under the continuum hypothesis \cite[Section~2]{JuhaszKunenRudin}.
De Caux obtained a collectionwise normal Dowker space under $\clubsuit$
\cite{deCaux}.
Todor\v{c}evi\'c obtained an example from a Luzin set
\cite[p.~53]{TodorcevicPartition} (see also \cite{SzeptyckiLuzin}).
All these results are consistent with $\ZFC$.

In 1996, Balogh obtained a Dowker space of size $2^{\aleph_0}$ in $\ZFC$ alone
\cite{Balogh}, giving one of the greatest steps in the search for small Dowker spaces in $\ZFC$ since Rudin's constructions.
Two years later, Kojman and Shelah constructed a Dowker space of size
$\aleph_{\omega+1}$ \cite{KojmanShelah}.

More recently, Rinot and Shalev gave constructions of small Dowker
spaces from a weakening of $\clubsuit$ called $\clubsuit_{\mathrm{AD}}$ \cite{RinotShalev}.
Rinot, Shalev and
Todor\v{c}evi\'c showed that $\diamondsuit(\mathfrak b)$ and the stick
principle each suffice for the existence of a Dowker space of cardinality $\aleph_1$
\cite{RinotShalevTodorcevic}.

In this paper, we prove that the existence of an
$\mathrm{HFD}_w$ matrix implies that a Dowker space of cardinality $\aleph_1$ exists.
More strongly, we prove the following.

\begin{maintheorem}\label{thm:hfd-dowker}
Under the existence of an $\mathrm{HFD}_w$ matrix,
there exists a collectionwise ultranormal
Hausdorff Dowker space of cardinality
$\aleph_1$ with a nonnormal square.
\end{maintheorem}

We recall the definition of an $\mathrm{HFD}_w$ matrix in Definition~\ref{def:hfd-w}.
A space is \emph{collectionwise
ultranormal} if every nonempty discrete family of nonempty closed sets
admits an expansion by a clopen partition of the space.

The existence of an $\mathrm{HFD}_w$ matrix on $\omega_1\times\omega_1$
is consistent with $\mathrm{MA}+\neg\mathrm{CH}$ (see
\cite[4.3 and~5.8]{JuhaszHFD} and
\cite[Theorem~3.4 and Corollary~3.6]{LSoukup}).
Thus Theorem~\ref{thm:hfd-dowker} yields the following, as a corollary.

\begin{maintheorem}\label{thm:MA-dowker}
The existence of a collectionwise ultranormal Dowker space of cardinality $\aleph_1$ with a nonnormal square is consistent with $\mathrm{MA}+\neg\mathrm{CH}$.
\end{maintheorem}

Since $\diamondsuit(\mathfrak b)$ implies the existence of a Dowker space of cardinality $\aleph_1$, it is natural to ask whether the same conclusion holds under $\mathfrak b=\aleph_1$ \cite[p.~236]{SzeptyckiSmallDowker}.
We prove that, actually, $\add(\M)=\aleph_1$ suffices by showing that this hypothesis implies the existence of an $\mathrm{HFD}_w$ matrix.
Here, $\add(\M)$ is the least cardinality of a collection of meager subsets of the real line whose union is not meager.
It is well-known that $\add(\M)\leq\mathfrak b$ \cite{blass}.

\begin{maintheorem}\label{thm:add-dowker}
If $\add(\M)=\aleph_1$, then there exists an $\mathrm{HFD}_w$ matrix
on $\omega_1\times\omega_1$, and hence a collectionwise ultranormal Dowker space of cardinality $\aleph_1$ with a nonnormal square.
\end{maintheorem}

Now we turn to the question of whether there exist small Dowker $P$-spaces in $\ZFC$.
Every normal $P$-space of cardinality $\leq\aleph_1$ is countably paracompact
\cite[Theorem~4.3]{Misra1972}.
Thus, the smallest possible cardinality of a Dowker $P$-space is $\aleph_2$.

Under $\mathrm{CH}$
and $\diamondsuit(E^{\omega_2}_{\omega_1})$, LaBerge constructed a locally
Lindel\"of Dowker $P$-space of size $\aleph_2$ \cite{LaBerge}. Szeptycki
obtained another Dowker $P$-space of the same size from the principle
$\diamondsuit^*(S)$ for some stationary $S\subseteq E^{\omega_2}_{\omega_1}$
\cite[Theorem~4]{Szeptycki}, and Rinot and Shalev obtained such a space
from $\mathrm{P}^{-}_{\omega_1}(\omega_2,2,\omega_2\sqsubseteq,\omega_1,
\{E^{\omega_2}_{\omega_1}\})$ \cite[Proposition~5.1]{RinotShalev}.
Kasai obtained a Dowker $P$-space of size $\aleph_2$ whose square is
itself Dowker under $\clubsuit^{2}_{\mathrm{AD}}(\{E^{\omega_2}_{\omega_1}\},
\omega,\omega_1;2)$
\cite{Kasai}.

In this paper, we present a $\ZFC$ construction of a Dowker $P$-space of cardinality $\aleph_2$.
More specifically, we prove the following.

\begin{maintheorem}[$\ZFC$]\label{thm:main}
There exists a collectionwise ultranormal locally Lindelöf Hausdorff Dowker $P$-space
$Y$ of cardinality $\aleph_2$ and character $\aleph_1$ whose square is
nonnormal.
\end{maintheorem}

As a corollary of the construction, we answer a question from Fremlin \cite[Problem FG]{FremlinProblems} by showing that the Dowker space from Theorem~\ref{thm:main} admits a Baire probability measure with no Borel extension in Corollary~\ref{cor:walk-baire-extension}.

We finish this section by outlining the structure of the paper.

\begin{itemize}
  \item Section~\ref{sec:hypothesis} introduces the trace guessing hypothesis
  and proves its equivalence to the existence of an $\mathrm{HFD}_w$ matrix.
  \item Section~\ref{sec:topology} constructs the space of
  Theorem~\ref{thm:hfd-dowker}.
  \item Section~\ref{sec:meager-ideal} proves Theorem~\ref{thm:add-dowker}.
  \item Section~\ref{sec:p-space} proves Theorem~\ref{thm:main}.
  \item Section~\ref{sec:conclusion} concludes the paper by discussing implications
  for open questions from the literature.
\end{itemize}

\section{Preliminaries}\label{sec:preliminaries}
We do not consider $0$ to be a limit ordinal.

Recall that a \emph{club} (\textbf{cl}osed and \textbf{u}n\textbf{b}ounded set) in a limit ordinal $\kappa$ is an unbounded set which is closed in the order topology, that is, it contains the supremum of each of its nonempty bounded subsets. A subset of $\kappa$ is \emph{stationary} if it meets every club in $\kappa$ \cite[Definition~8.1]{Jech}.
If $\kappa$ is regular and uncountable, the intersection of fewer
than $\kappa$ clubs in $\kappa$ is a club (see e.g. \cite[Theorem~8.3]{Jech} or \cite[Section~III.6]{Kunen}).

In this paper, we consider an ideal $\mathcal I$ on a set $X$ to be a collection of subsets of $X$ that is $\subseteq$-closed downwards, contains the empty set and is closed under finite unions.
Thus, we allow $\mathcal I$ to be $\mathcal P(X)$.
If $\mathcal I\neq\mathcal P(X)$, we say that $\mathcal I$ is a \emph{proper} ideal on $X$.
For every collection $\mathcal Z$ of subsets of $X$, there exists the smallest ideal on $X$ containing $\mathcal Z$, called the \emph{ideal generated} by $\mathcal Z$.

Given an ideal $\mathcal I$ on a set $X$, we say that a subset $E$ of $X$ is \emph{$\mathcal I$-positive} if $E\in\mathcal I^+=\mathcal P(X)\setminus\mathcal I$.

Let $\lambda$ and $\kappa$ be infinite regular cardinals with $\lambda<\kappa$. Write $E^\kappa_{\lambda}=\{\delta<\kappa:\cf(\delta)=\lambda\}$.
It is well known that, under these conditions, $E^\kappa_{\lambda}$ is a stationary subset of $\kappa$ (see e.g. \cite[p.~94, following (8.4)]{Jech}).

\begin{definition}
We say that a stationary subset $T$ of a regular uncountable cardinal $\theta$
\emph{reflects at} $\beta<\theta$ if $\cf(\beta)>\omega$ and
$T\cap\beta$ is stationary in $\beta$, meaning that it meets every club
in $\beta$. We say that $T$ is \emph{reflecting} if it reflects at some
$\beta<\theta$, and \emph{nonreflecting} otherwise.
\end{definition}

As mentioned, for example, in \cite[Introduction]{RinotShalev}, it is well known that $E^{\lambda^+}_{\lambda}$ is a nonreflecting
stationary subset of $\lambda^+$ for every infinite regular cardinal
$\lambda$.
For the sake of completeness, we sketch a proof below.

\begin{lemma}\label{lem:nonreflection}
Let $\lambda$ be an infinite regular cardinal. For every nonzero limit
ordinal $\beta<\lambda^+$, there exists
$\bar d=\langle d_\xi:\xi<\cf(\beta)\rangle$ in $\beta$ with the
following properties.
\begin{enumerate}[label=(\roman*)]
  \item $\bar d$ is unbounded in $\beta$.
  \item $\bar d$ is strictly increasing.
  \item $\bar d$ is continuous, that is,
    $d_\xi=\sup_{\eta<\xi}d_\eta$ at every nonzero limit $\xi<\cf(\beta)$.
  \item $d_0=0$ and $d_\xi\notin E^{\lambda^+}_{\lambda}$ for all
    $\xi<\cf(\beta)$.
\end{enumerate}
\end{lemma}

\begin{proof}
Fix an unbounded sequence
$\langle e_\xi:\xi<\cf(\beta)\rangle$ in $\beta$.
We proceed recursively.
Let $d_0=0$.
At a successor stage $\xi+1<\cf(\beta)$, let
$d_{\xi+1}=\max\{d_\xi,e_\xi\}+1$, which is below $\beta$ as $\beta$ is
a limit ordinal. At a nonzero limit stage $\xi<\cf(\beta)$, put
$d_\xi=\sup_{\eta<\xi}d_\eta$. Then $d_\xi<\beta$ since
$\xi<\cf(\beta)$, and $\cf(d_\xi)\leq |\xi|<\lambda$ since
$\xi<\cf(\beta)\leq\lambda$.
Thus every $d_\xi$ lies outside $E^{\lambda^+}_{\lambda}$, since it is
zero, a successor, or of cofinality less than $\lambda$. The sequence
is unbounded since $e_\xi<d_{\xi+1}$ for every $\xi<\cf(\beta)$.
\end{proof}

\begin{corollary}\label{cor:nonreflection}
Let $\lambda$ be an infinite regular cardinal. For every nonzero limit
ordinal $\beta<\lambda^+$, the set $E^{\lambda^+}_{\lambda}\cap\beta$
is nonstationary in $\beta$. In particular, $E^{\lambda^+}_{\lambda}$
is a nonreflecting stationary subset of $\lambda^+$.
\end{corollary}

\begin{proof}
As recalled above, $E^{\lambda^+}_{\lambda}$ is stationary in $\lambda^+$.

Fix a nonzero limit ordinal $\beta<\lambda^+$ and let $\bar d=\langle d_\xi:\xi<\cf(\beta)\rangle$ be as in
Lemma~\ref{lem:nonreflection}. Then $\{d_\xi:\xi<\cf(\beta)\}$
is closed in $\beta$ by continuity, unbounded in $\beta$ by cofinality,
and disjoint from $E^{\lambda^+}_{\lambda}$. Thus
$E^{\lambda^+}_{\lambda}\cap\beta$ misses a club in $\beta$.
\end{proof}

\section{Trace guessing and weak HFD matrices}\label{sec:hypothesis}

In this section we introduce the trace guessing hypothesis, a combinatorial principle that will be used to construct a Dowker space of cardinality $\aleph_1$ in Section~\ref{sec:topology}.
We prove that the trace guessing hypothesis is equivalent to the existence of an $\mathrm{HFD}_w$ matrix.

\begin{definition}\label{def:trace-ideals}
Let $S\subseteq\omega_1$ consist of limit ordinals, and fix a sequence
$\vec A=\langle A_\delta:\delta\in S\rangle$ with $A_\delta\subseteq\delta$.

For each $\delta\in S$, the \emph{trace ideal on $\delta$ with respect to $\vec A$} is the ideal $\J_{\delta, \vec A}$ on $\delta$ generated by
  \[
    \{C\subseteq\delta : C\text{ is bounded in }\delta\}\cup\{A_\eta\cap\delta : \eta\in S,\ \eta>\delta\}.
  \]
  Explicitly, for $E\subseteq\delta$,
  \[
    E\in\J_{\delta, \vec A}
    \iff \exists\,\gamma<\delta\,\exists\,F\in[S\setminus(\delta+1)]^{<\omega}\,\Big(
    E\setminus(\gamma+1)\subseteq\bigcup_{\eta\in F} A_\eta\Big).
  \]
\end{definition}

When $\vec A$ is fixed and clear from the context, write $\J_\delta=\J_{\delta,\vec A}$ for $\delta\in S$.

\begin{definition}\label{def:abstract-hypothesis}
$\mathsf{TG}$ (trace guessing) is the statement that there exist
a set $S\subseteq\omega_1$ and a sequence $\vec A=\langle A_\delta:\delta\in S\rangle$
with $A_\delta\subseteq\delta$ such that the following hold.
\begin{enumerate}[label=(\roman*),ref=\roman*]
  \item\label{item:stationarity} $S$ is a stationary set of limit ordinals.
  \item\label{item:club-guessing} For every $B\in[\omega_1]^{\omega_1}$
    there exists a club $C\subseteq\omega_1$ such that $A_\delta\cap B\notin\J_{\delta,\vec A}$
    for every $\delta\in S\cap C$.
\end{enumerate}
In this case, we say that $(S,\vec A)$ witnesses $\mathsf{TG}$.
\end{definition}
Condition~(\ref{item:club-guessing}) is equivalent to saying that
$\{\delta\in S:A_\delta\cap B\in\J_\delta\}$ is nonstationary
for every $B\in[\omega_1]^{\omega_1}$.

\begin{lemma}\label{lem:disjoint-traces}
Let $S$ and $\vec A$ be as in Definition~\ref{def:trace-ideals}.
For every $\beta<\omega_1$, there exists a family of pairwise disjoint sets
$\langle T_\delta:\delta\in S\cap(\beta+1)\rangle$ such that, for every $\delta\in S\cap(\beta+1)$, $T_\delta\subseteq A_\delta$
and $A_\delta\setminus T_\delta\in\J_\delta$.
\end{lemma}

\begin{proof}
Enumerate $S\cap(\beta+1)$ without repetitions as
$\langle\delta_n:n<k\rangle$, where $k\leq\omega$. For each $n<k$, put
\[
  T_{\delta_n}=A_{\delta_n}\setminus\bigcup_{m<n}A_{\delta_m}.
\]
These sets are pairwise disjoint. For each $m<n$, the set
$A_{\delta_m}\cap\delta_n$ is bounded in $\delta_n$ if $\delta_m<\delta_n$,
and is a generator of $\J_{\delta_n}$ if $\delta_m>\delta_n$.
In either case it belongs to $\J_{\delta_n}$.
Thus $A_{\delta_n}\setminus T_{\delta_n}$ is contained in a finite union
of members of $\J_{\delta_n}$ and hence belongs to $\J_{\delta_n}$.
\end{proof}

Now we state the definition of an $\mathrm{HFD}_w$ matrix in the following equivalent form.

\begin{definition}[{\cite[Proposition~2.6]{JuhaszHFD}}]\label{def:hfd-w}
A function $F:\omega_1\times\omega_1\to 2$ is an
\emph{$\mathrm{HFD}_w$} matrix (weakly hereditarily finally dense matrix) if every uncountable $B\subseteq\omega_1$
contains a countably infinite set $D$ for which there exists
$\alpha<\omega_1$ such that
\[
  \forall E\in\bigl[\omega_1\setminus \alpha\bigr]^{<\omega}\;
  \forall h\in2^E\;\exists\xi\in D\;\forall\eta\in E\;\left(
  F(\xi,\eta)=h(\eta)\right).
\]
\end{definition}

\begin{proposition}\label{prop:hfd-guessing}
Let $F:\omega_1\times\omega_1\to 2$ be an $\mathrm{HFD}_w$ matrix, and put
\[
  A_\delta=\{\xi<\delta:F(\xi,\delta)=1\}\qquad(\delta\in E^{\omega_1}_{\omega}).
\]
Let $\langle \J_\delta:\delta\in E^{\omega_1}_{\omega}\rangle$ be the family
of trace ideals from Definition~\ref{def:trace-ideals}.
Then for every $B\in[\omega_1]^{\aleph_1}$, the set
$\{\delta\in E^{\omega_1}_{\omega} : A_\delta\cap B\in\J_\delta\}$
is nonstationary in $\omega_1$.
In particular, $\mathsf{TG}$ holds.
\end{proposition}

\begin{proof}
Fix an uncountable $B\subseteq\omega_1$ and let $S=E^{\omega_1}_\omega$.
Suppose that $N=\{\delta\in S:A_\delta\cap B\in\J_\delta\}$ is stationary.
For each $\delta\in N$, choose $\gamma_\delta<\delta$ and a finite set
$E_\delta\subseteq S\setminus(\delta+1)$ such that
\[
  (A_\delta\cap B)\setminus(\gamma_\delta+1)
  \subseteq\bigcup_{\eta\in E_\delta}A_\eta.
\]

By Fodor's lemma, there exist a stationary set $N'\subseteq N$ and
$\gamma<\omega_1$ such that $\gamma_\delta=\gamma$ for every $\delta\in N'$.
Fix a
countably infinite $D\subseteq B\setminus(\gamma+1)$ and $\alpha<\omega_1$ as in Definition~\ref{def:hfd-w}.
Choose $\delta\in N'$ such that $\delta>\max\{\sup D, \alpha\}$.

Set $E=\{\delta\}\cup E_\delta$ and define $h\in 2^E$ by
\[
  h(\eta)=
  \begin{cases}
    1, & \text{if }\eta=\delta,\\
    0, & \text{if }\eta\in E_\delta.
  \end{cases}
\]
Since $E\subseteq\omega_1\setminus\alpha$,
there exists $\xi\in D$ such that $F(\xi,\eta)=h(\eta)$ for every $\eta\in E$.
Since $\gamma<\xi<\delta$, we have
$\xi\in(A_\delta\cap B)\setminus(\gamma_\delta+1)$ but
$\xi\notin\bigcup_{\eta\in E_\delta}A_\eta$, a contradiction.
Thus $N$ is nonstationary.

By Corollary~\ref{cor:nonreflection} with $\lambda=\omega$, $S$ is stationary.
Thus $(S,\vec A)$ witnesses $\mathsf{TG}$, where
$\vec A=\langle A_\delta:\delta\in S\rangle$.
\end{proof}

It is well-known that every stationary subset of $\omega_1$ can be partitioned into $\omega_1$ many pairwise disjoint stationary sets (see e.g. \cite[Theorem~8.10]{Jech}).
Also, recall that as $\omega_1\leq \mathfrak c$, the product space $2^{\omega_1}$ is separable (see e.g. \cite[Theorem~2.3.15]{Engelking}).

\begin{proposition}\label{prop:tg-hfd-equivalence}
The hypothesis $\mathsf{TG}$ holds if and only if there exists an
$\mathrm{HFD}_w$ matrix.
\end{proposition}

\begin{proof}
By Proposition~\ref{prop:hfd-guessing}, it remains to prove that if
$\mathsf{TG}$ holds, then there exists an $\mathrm{HFD}_w$ matrix. Fix a witness
$(S,\vec A)$ to $\mathsf{TG}$.
By the stationary splitting theorem (see \cite[Theorem~8.10]{Jech}),
partition $S$ into $\omega$ many pairwise disjoint stationary sets
$\langle S_n:n<\omega\rangle$.

Fix a dense subset $\{d_n:n\in\omega\}$ in $2^{\omega_1}$.

For each $\nu<\omega_1$, apply Lemma~\ref{lem:disjoint-traces} to fix
a pairwise disjoint family
$\langle T_\delta^\nu:\delta\in S\cap(\nu+1)\rangle$ with
$T_\delta^\nu\subseteq A_\delta$ and
$A_\delta\setminus T_\delta^\nu\in\J_\delta$ for all
$\delta\in S\cap(\nu+1)$. Define $F:\omega_1\times\omega_1\to 2$ by
\[
  F(\xi,\nu)=
  \begin{cases}
    d_n(\nu), & \text{if }\xi\in T_\delta^\nu\text{ for some }
                \delta\in S_n\cap(\nu+1),\\
    0, & \text{otherwise}.
  \end{cases}
\]
$F$ is well-defined since the sets $\langle T_\delta^\nu: \delta\in S\cap(\nu+1)\rangle$ are pairwise disjoint.

Fix $B\in[\omega_1]^{\aleph_1}$ and let $C_B$ be a club as in
Definition~\ref{def:abstract-hypothesis}(\ref{item:club-guessing}).
For each $n\in\omega$, choose $\delta_n\in S_n\cap C_B$. Put
$\beta=\sup_{n<\omega}(\delta_n+1)<\omega_1$ and $D=B\cap\beta$.
The set $D$ is countable and contains $A_{\delta_0}\cap B\subseteq \delta_0\cap B$, which is
$\J_{\delta_0}$-positive and hence unbounded in the limit ordinal $\delta_0$.
Thus $D$ is countably infinite.

Fix $E\in[\omega_1\setminus\beta]^{<\omega}$ and $h\in 2^E$.
Choose $n<\omega$ with $d_n\restriction E=h$. For every $\nu\in E$ we have
$\delta_n<\beta\leq\nu$, so $A_{\delta_n}\setminus T_{\delta_n}^\nu\in\J_{\delta_n}$.
Since $A_{\delta_n}\cap B\notin\J_{\delta_n}$ and $\J_{\delta_n}$ is closed under
finite unions and subsets, we can choose
\[
  \xi\in (A_{\delta_n}\cap B)\setminus
    \bigcup_{\nu\in E}(A_{\delta_n}\setminus T_{\delta_n}^\nu).
\]
Then $\xi\in D$ and $\xi\in T_{\delta_n}^\nu$ for every $\nu\in E$.
By the definition of $F$, we have $F(\xi,\nu)=d_n(\nu)=h(\nu)$ for
every $\nu\in E$. Thus $D$ and $\beta$ witness the condition in
Definition~\ref{def:hfd-w}, so $F$ is an $\mathrm{HFD}_w$ matrix.
\end{proof}

Fix a witness $(S,\vec A)$ for $\mathsf{TG}$. For any countable family
of uncountable subsets of $\omega_1$, the intersection of their guessing
clubs is a club. Every $\delta\in S$
in this intersection satisfies $A_\delta\cap B\notin\J_\delta$ for every
$B$ in the family. For the family $\{\omega_1\setminus\gamma:\gamma<\omega_1\}$,
each $\delta\in S$ fails on the target $\omega_1\setminus\delta$, which
is disjoint from $A_\delta$.

\section{Dowker spaces under the trace guessing hypothesis}\label{sec:topology}
Fix a witness $(S,\vec A)$ to $\mathsf{TG}$.
With the notation of Section~\ref{sec:hypothesis}, we construct the Dowker space
of Theorem~\ref{thm:hfd-dowker}.

If $(a, b)$ is an ordered pair, we write $\pi_1(a, b) = a$ and $\pi_2(a, b) = b$ for the first and second projections, respectively.

\begin{definition}\label{def:topology}
Let $X=\omega_1\times\omega$. For each $y\in X$ of the form $(\delta,n+1)$ for some
$\delta\in S$ and $n\in\omega$, let
\[
  D_y=A_\delta\times\{n\}\qquad \text{and}\qquad
  \N_y=\{E\subseteq D_y:\pi_1[E]\in\J_\delta\}.
\]
For all other $y\in X$, let $D_y=\varnothing$ and
$\N_y=\{\varnothing\}$. Declare $U\subseteq X$ to be open if and only if
\[
  \forall y \in U\,(D_y\setminus U\in\N_y).
\]
\end{definition}
We must check that this definition gives a topology on $X$.

\begin{lemma}\label{lem:closed}
The open sets in Definition~\ref{def:topology} define a $T_1$ topology on $X$. In this
topology, $H\subseteq X$ is closed if and only if
\[
  D_y\cap H\in\N_y\qquad\text{for every }y\in X\setminus H.
\]
\end{lemma}

\begin{proof}
Each $\N_y$ is closed under subsets and finite unions and contains
the finite subsets of $D_y$.
\begin{itemize}
  \item The empty set is trivially open and $X$ is open since
    $D_y\setminus X=\varnothing\in\N_y$ for every $y\in X$.
  \item If $\mathcal U$ is a collection of open sets and
    $y\in\bigcup\mathcal U$, choose $U\in\mathcal U$ with $y\in U$.
    Then $D_y\setminus\bigcup\mathcal U\subseteq D_y\setminus U\in\N_y$, so $\bigcup\mathcal U$ is open.
  \item If $U,V$ are open and $y\in U\cap V$, then
    \[
      D_y\setminus(U\cap V)=(D_y\setminus U)\cup(D_y\setminus V)
      \in\N_y.
    \]
    Thus $U\cap V$ is open.
\end{itemize}

For any $x\in X$, the set
$X\setminus\{x\}$ is open by Definition~\ref{def:topology} since for every $y\in X\setminus\{x\}$, $D_y\setminus(X\setminus\{x\})=D_y\cap\{x\}\in\N_y$. Thus the topology is $T_1$.

A set $H\subseteq X$ is closed if and only if $X\setminus H$ is open.
By Definition~\ref{def:topology}, this holds if and only if
$D_y\setminus(X\setminus H)=D_y\cap H\in\N_y$ for every $y\in X\setminus H$.
\end{proof}

Recall that a \emph{retraction}
of a topological space $Y$ onto a subspace $A$ is a continuous map $r:Y\to A$ such that $r(a)=a$ for
every $a\in A$. If such a map exists, then $A$ is a \emph{retract} of $Y$.

\begin{lemma}\label{lem:local-retraction}
Let $\beta<\omega_1$ and write $X_{\leq\beta}=(\beta+1)\times\omega$. Then the
following hold.
\begin{enumerate}[label=(\roman*)]
  \item $X_{\leq\beta}$ is clopen in $X$.
  \item Every nonempty closed subset of $X_{\leq\beta}$ is a retract of $X_{\leq\beta}$.
\end{enumerate}
\end{lemma}

\begin{proof}
\textbf{(i)} If $y\in X_{\leq\beta}$, then $D_y\subseteq X_{\leq\beta}$, so $D_y\setminus X_{\leq\beta}=\varnothing\in\N_y$. Thus $X_{\leq\beta}$ is open.

To see it is closed, fix $y\in X\setminus X_{\leq\beta}$.
Assume first that $y=(\delta,n+1)$ with $\delta\in S$ and $n\in \omega$. Then $\pi_1[D_y\cap X_{\leq\beta}]\subseteq\beta+1$ and is therefore
bounded in $\delta$. If $y\notin X_{\leq\beta}$ is some other point, then $D_y\cap X_{\leq\beta}=\varnothing$. Thus, by Lemma~\ref{lem:closed}, $X_{\leq\beta}$ is closed.

\textbf{(ii)} By Lemma~\ref{lem:disjoint-traces}, there exists a family
$\langle T_\delta:\delta\in S\cap(\beta+1)\rangle$ of pairwise disjoint sets such that for every $\delta\in S\cap(\beta+1)$, $T_\delta\subseteq A_\delta$ and $A_\delta\setminus T_\delta\in\J_\delta$.
For each $y\in X_{\leq\beta}$, define
\[
  R_y=\begin{cases}
    T_\delta\times\{n\}, & \text{if } y=(\delta,n+1) \text{ for some } \delta\in S \text{ and } n\in \omega,\\
    \varnothing, & \text{otherwise}.
  \end{cases}
\]
Then $R_y\subseteq D_y$
and $D_y\setminus R_y\in\N_y$ for every $y\in X_{\leq\beta}$. Also, the sets $R_y$ are
pairwise disjoint.

Fix a nonempty closed subset $A$ of $X_{\leq\beta}$ and a point $a_0\in A$.
Fix an element $\halt\notin X$ and define
$p:X_{\leq\beta}\cup\{\halt\}\to X_{\leq\beta}\cup\{\halt\}$
by
\[
  p(x)=\begin{cases}
    y, & \text{if } x\in R_y \text{ for some } y\in X_{\leq\beta},\\
    \halt, & \text{otherwise}.
  \end{cases}
\]
For each $x\in X_{\leq\beta}$, let
$\sigma_x=\langle p^n(x):n\in\omega\rangle$, where $p^0(x)=x$ and $p^{n+1}(x)=p(p^n(x))$ for each $n\in\omega$.
Define $r:X_{\leq\beta}\to A$ by
\[
  r(x)=\begin{cases}
    \text{the first term of } \sigma_x \text{ in } A,
      & \text{if } \sigma_x \text{ has a term in } A,\\
    a_0, & \text{otherwise}.
  \end{cases}
\]
Then $r(x)=x$ for every $x\in A$.
Moreover, if $x\in R_y\setminus A$, then $p(x)=y$, so $\sigma_x$
starts with $x$ and continues with $\sigma_y$. Hence $r(x)=r(y)$.

To see that $r$ is continuous, let $H$ be closed in $A$, hence closed in $X$.
Fix $y\in X_{\leq\beta}\setminus r^{-1}[H]$. We have
\[
  D_y\cap r^{-1}[H]\subseteq (D_y\setminus R_y)\cup(D_y\cap H).
\]
Indeed, let $x\in D_y\cap r^{-1}[H]$ with $x\notin D_y\setminus R_y$.
Then $x\in R_y$. If $x\notin A$, then $r(x)=r(y)\notin H$ by the choice of $y$,
contradicting $x\in r^{-1}[H]$. Hence $x\in A$, so $x=r(x)\in H$ and
$x\in D_y\cap H$.

The first set on the right belongs to $\N_y$ by the choice of $R_y$.
The second belongs to $\N_y$ by Lemma~\ref{lem:closed}, since $r$ fixes $H$
and thus $y\notin H$. Therefore $D_y\cap r^{-1}[H]\in\N_y$.
For $y\notin X_{\leq\beta}$, we also have $D_y\cap r^{-1}[H]\in\N_y$, since
$r^{-1}[H]\subseteq X_{\leq\beta}$ and $X_{\leq\beta}$ is closed.
Lemma~\ref{lem:closed} now shows that $r^{-1}[H]$ is closed in $X$ and hence
in $X_{\leq\beta}$.
\end{proof}

For each $H\subseteq X$ and $n\in\omega$, we define
\[
  H(n)=\{\xi<\omega_1:(\xi,n)\in H\}.
\]

\begin{lemma}\label{lem:propagation}
Assume that $H$ is closed in $X$ and that $|H(n)|=\omega_1$.
Then there exists a
club $C\subseteq\omega_1$ such that $S\cap C\subseteq H(n+1)$.
In particular, $|H(n+1)|=\omega_1$.
\end{lemma}

\begin{proof}
By Definition~\ref{def:abstract-hypothesis}(\ref{item:club-guessing}), fix a club $C\subseteq\omega_1$ such that
$A_\delta\cap H(n)\notin\J_\delta$ for every $\delta\in S\cap C$.
We claim that $S\cap C\subseteq H(n+1)$.

Indeed, fix $\delta \in S\cap C$ and put $y=(\delta,n+1)$.
Then $\pi_1[D_y\cap H]=A_\delta\cap H(n)\notin \J_\delta$, so
$D_y\cap H\notin\N_y$. By Lemma~\ref{lem:closed}, $y\in H$, so $\delta\in H(n+1)$.
\end{proof}

\begin{lemma}\label{lem:disjoint-closed-sets}
No two disjoint closed subsets of $X$ have size $\omega_1$.
\end{lemma}

\begin{proof}
Suppose $H$ and $K$ are disjoint closed subsets of $X$, both of size $\omega_1$.
Since $\omega_1$ is regular and uncountable, there exist $n_H,n_K<\omega$
such that $|H(n_H)|=|K(n_K)|=\omega_1$.
Without loss of generality, we may assume that $n_H\leq n_K$.
Then $n_K-n_H$ applications of Lemma~\ref{lem:propagation} show that $|H(n_K)|=\omega_1$, so there exists
$n\in\omega$ with $|H(n)|=|K(n)|=\omega_1$. A further application to each
set yields clubs $C_H,C_K\subseteq\omega_1$ such that
\[
  S\cap C_H\cap C_K\subseteq H(n+1)\cap K(n+1).
\]
Since $S$ is stationary, this intersection is nonempty, a contradiction.
\end{proof}

\begin{lemma}\label{lem:metric-constancy}
Let $F$ be closed in $X$, let $M$ be a nonempty metrizable space,
and let $f:F\to M$ be continuous. Then there exists a countable set $E\subseteq F$ such that $f|(F\setminus E)$ is constant.
\end{lemma}

\begin{proof}
If $|F|<\omega_1$, take $E=F$ and any $m\in M$. Suppose that $|F|=\omega_1$.
Without loss of generality, we may assume that $f[F]=M$.
By Bing's metrization theorem
\cite[Theorem~4.4.8]{Engelking}, fix a base
$\mathcal B=\bigcup_{n\in\omega}\mathcal B_n$ for $M$, where each
$\mathcal B_n$ is a discrete collection of nonempty open sets.

For every $n \in \omega$, $|\mathcal B_n|\leq \omega$.
Otherwise, assume for some $n \in \omega$ that $|\mathcal B_n|\geq\omega_1$.
For each $U \in \mathcal B_n$, let $x_U\in U$.
Let $Z=\{x_U:U\in\mathcal B_n\}$.
Since $\mathcal B_n$ is a discrete collection, $Z$ is a closed discrete subset of $M$ of size
$\omega_1$. Partition it into two sets of size $\omega_1$, $Z_1$ and $Z_2$. Then $f^{-1}[Z_1]$ and $f^{-1}[Z_2]$ are disjoint closed subsets of $F$ of cardinality $\omega_1$. This contradicts Lemma~\ref{lem:disjoint-closed-sets}.

As $\mathcal B=\bigcup_{n\in\omega}\mathcal B_n$, it follows that $|\mathcal B|\leq \omega$.
Let
\[
  E=\bigcup\{f^{-1}[U]:U\in\mathcal B,\ |f^{-1}[U]|<\omega_1\}.
\]
Since a union of countably many countable sets is countable, $|E|\leq \omega$.
We claim that $f|(F\setminus E)$ is constant. If $f[F\setminus E]$ contains distinct
points $u_0$ and $u_1$, choose $U_0,U_1\in\mathcal B$ containing $u_0$
and $u_1$, respectively, with disjoint closures in $M$. For each
$i\in\{0,1\}$, choose $x_i\in F\setminus E$ such that $f(x_i)=u_i$.
If $|f^{-1}[U_i]|<\omega_1$, then $f^{-1}[U_i]\subseteq E$ by the
definition of $E$, contrary to $x_i\in f^{-1}[U_i]\setminus E$.
Since $|F|=\omega_1$, we have $|f^{-1}[U_i]|=\omega_1$ for each
$i<2$. Thus the
preimages of their closures are disjoint closed subsets of $X$ of
size $\omega_1$, again contradicting Lemma~\ref{lem:disjoint-closed-sets}.
\end{proof}

\begin{proposition}\label{prop:metric-extension}
Every continuous map from a closed subspace of $X$ to a nonempty
metrizable space extends continuously over $X$.
\end{proposition}

\begin{proof}
Let $F$ be closed in $X$, let $M$ be a nonempty metrizable space,
and let $f:F\to M$ be continuous. If $F=\varnothing$, any constant
map from $X$ to $M$ extends $f$. Assume that $F\ne\varnothing$.

By Lemma~\ref{lem:metric-constancy}, fix a countable set $E\subseteq F$ and $m\in M$ such that $f|(F\setminus E)$ is constant with some value $m$.
Since $\omega_1$ is regular, fix $\beta<\omega_1$ such that $E\subseteq X_{\leq\beta}$ and $F\cap X_{\leq\beta}\ne\varnothing$. Apply Lemma~\ref{lem:local-retraction}
to obtain a retraction $r:X_{\leq\beta}\to F\cap X_{\leq\beta}$. Define $g:X\to M$
by setting $g(x)=f(r(x))$ for $x\in X_{\leq\beta}$ and $g(x)=m$ for
$x\notin X_{\leq\beta}$. The two pieces of the domain are clopen, so $g$ is
continuous.

It remains to see that $g$ extends $f$.
Let $x \in F$ be arbitrary.
If $x\in F\cap X_{\leq\beta}$, then $g(x)=f(r(x))=f(x)$ since $r$ is a retraction. If $x\in F\setminus X_{\leq\beta}$, then $x\notin E$ and $g(x)=m=f(x)$.
\end{proof}

A version of the proposition below was announced in \cite{Chang}.
The authors did not have access to the proof, so we include a proof here for the sake of completeness.
\begin{proposition}[{\cite{Chang}}]\label{prop:chang}
Let $X$ be a $T_1$ topological space such that
every continuous map from a closed subspace of $X$ to a nonempty metric space extends continuously over $X$.

Then $X$ is Hausdorff and collectionwise ultranormal. More precisely,
for every nonempty discrete family $\langle F_i:i\in I\rangle$ of nonempty
closed subsets of $X$, there exists a clopen partition $\langle U_i:i\in I\rangle$
of $X$ with $F_i\subseteq U_i$ for each $i\in I$.
\end{proposition}

\begin{proof}
Let $\langle F_i:i\in I\rangle$ be a nonempty discrete family
of nonempty closed subsets of $X$. Since this family is discrete, the union
$F=\bigcup_{i\in I}F_i$ is closed, and each $F_i$ is open in $F$.
Endow $I$ with the discrete metric and define $f:F\to I$ by $f(x)=i$
for $x\in F_i$. This map is continuous and extends to a continuous
$g:X\to I$ by hypothesis. The fibers of $g$
form a clopen partition of $X$, with $F_i\subseteq g^{-1}[\{i\}]$ for each
$i\in I$.

It remains to see that $X$ is Hausdorff.
Let $x,y\in X$ be distinct points. The map $f:\{x,y\}\to \{x, y\}$ defined by $f(x)=x$ and $f(y)=y$ is continuous, so it extends to a continuous map $g:X\to \{x,y\}$. Then $g^{-1}[\{x\}]$ and $g^{-1}[\{y\}]$ are disjoint clopen sets containing $x$ and $y$, respectively.
\end{proof}

Now we aim to prove the space is not countably metacompact.

As in \cite[Corollary~3.9]{RinotShalev}, the complements of the unions of
the first $n+1$ levels, for $n\in\omega$, form a decreasing sequence of
closed sets of size $\omega_1$.

\begin{proposition}[{\cite[Proposition~3.1]{GaoQuWang}}]\label{prop:closed-refinement}
An increasing countable open cover $\langle U_n:n\in\omega\rangle$ of a
space $Y$ has a point-finite open refinement if and only if there exists
an increasing sequence $\langle F_n:n\in\omega\rangle$ of closed subsets
of $Y$ with $F_n\subseteq U_n$ for all $n\in\omega$ and
$Y=\bigcup_{n\in\omega}F_n$.
\end{proposition}

\begin{proposition}\label{prop:open-cover}
The sets $W_n=\omega_1\times(n+1)$, for $n\in\omega$, form an
increasing open cover of $X$ with no point-finite open refinement.
Thus, $X$ is not countably metacompact.
\end{proposition}

\begin{proof}
For every $y\in W_n$ we have $D_y\subseteq W_n$, so $W_n$ is
open by Definition~\ref{def:topology}. The sequence
$\langle W_n\rangle_{n\in\omega}$ is increasing and covers $X$.
If this cover had a point-finite open refinement, by
Proposition~\ref{prop:closed-refinement} we would have closed sets
$P_n\subseteq W_n$ such that $X=\bigcup_{n\in\omega}P_n$.
By Lemma~\ref{lem:disjoint-closed-sets}, no two disjoint
closed sets have size $\omega_1$. Since $X\setminus W_n$ is closed and
contains the whole level $\omega_1\times\{n+1\}$, it follows that
$|P_n|<\omega_1$ for every $n\in\omega$. By the regularity of $\omega_1$,
$\left|\bigcup_{n\in\omega}P_n\right|<\omega_1$, a contradiction.
\end{proof}

\begin{proposition}\label{prop:nonnormal-square}
The space $X^2$ is not normal.
\end{proposition}

\begin{proof}
Define $s:X\to X$ by $s(\alpha,n)=(\alpha,n+1)$. We claim that $s$ is continuous.
For that purpose, let $U$ be open in $X$ and fix $y\in s^{-1}[U]$.

If $y=(\delta,n+1)$ for some $\delta\in S$ and $n\in\omega$, then $s$ maps
$D_y$ onto $D_{s(y)}$ and preserves the first coordinate. Hence
\[
  \pi_1[D_y\setminus s^{-1}[U]]
  =\pi_1[D_{s(y)}\setminus U]\in\J_\delta.
\]
In the remaining cases $D_y=\varnothing$. Thus
$D_y\setminus s^{-1}[U]\in\N_y$ for every $y\in s^{-1}[U]$, so
$s^{-1}[U]$ is open by Definition~\ref{def:topology}.

By Propositions~\ref{prop:metric-extension} and~\ref{prop:chang}, $X$ is
Hausdorff. Therefore the diagonal $\Delta=\{(x,x):x\in X\}$ and the graph
$\Gamma_s=\{(x,s(x)):x\in X\}$ are disjoint closed sets in $X^2$.

Suppose that $X^2$ is
normal. By Urysohn's lemma, there exists a continuous map
$f:X^2\to[0,1]$ with $f|_\Delta=0$ and $f|_{\Gamma_s}=1$.

For each $\xi<\omega_1$, define the continuous map $f_\xi:X\to[0,1]$ by
$f_\xi(z)=f((\xi,0),z)$. By Lemma~\ref{lem:metric-constancy}, choose a countable set
$E_\xi\subseteq X$ such that $f_\xi$ is constant on
$X\setminus E_\xi$. Since $\omega_1$ is regular, $\pi_1[E_\xi]$ is bounded
in $\omega_1$. Choose $b(\xi)<\omega_1$ with $\pi_1[E_\xi]\subseteq b(\xi)$.
Then $f_\xi$ is constant on $[b(\xi),\omega_1)\times\omega$.
Let
\[
  C_b=\{\delta<\omega_1:\delta\text{ is a limit ordinal and }
  b[\delta]\subseteq\delta\}.
\]
Then $C_b$ is a club in $\omega_1$. Applying
Definition~\ref{def:abstract-hypothesis}(\ref{item:club-guessing}) to
$B=\omega_1$, fix a club $C$ such that $A_\delta\notin\J_\delta$ for
every $\delta\in S\cap C$.

Fix $\delta\in S\cap C\cap C_b$ and put $p=(\delta,1)$ and
$q=s(p)=(\delta,2)$. For every $\xi<\delta$, both $p$ and $q$ belong to
$[b(\xi),\omega_1)\times\omega$, so $f((\xi,0),p)=f((\xi,0),q)$.
Thus the closed set
\[
  H=\{x\in X:f(x,p)=f(x,q)\}
\]
contains $D_p=A_\delta\times\{0\}$. Since $A_\delta\notin\J_\delta$,
we have $D_p\cap H\notin\N_p$, so $p\in H$ by Lemma~\ref{lem:closed}.
But $(p,p)\in\Delta$ and $(p,q)\in\Gamma_s$, so
$f(p,p)=0$ and $f(p,q)=1$, a contradiction.
\end{proof}

\begin{proof}[Proof of Theorem~\ref{thm:hfd-dowker}]
Assume the existence of an $\mathrm{HFD}_w$ matrix on $\omega_1\times\omega_1$.
By Proposition~\ref{prop:hfd-guessing}, fix a witness $(S,\vec A)$
to $\mathsf{TG}$, and let $X$ be the space given by Definition~\ref{def:topology}.

By Proposition~\ref{prop:metric-extension}, every continuous map from a
closed subspace of $X$ to a nonempty metrizable space extends continuously
over $X$. Thus $X$ is Hausdorff and collectionwise ultranormal by
Proposition~\ref{prop:chang}.
By Proposition~\ref{prop:open-cover}, $\langle W_n:n\in\omega\rangle$ is a
countable open cover of $X$ with no point-finite open refinement.
This cover witnesses the failure of countable paracompactness, so $X$ is a
Dowker space.
By Proposition~\ref{prop:nonnormal-square}, $X^2$ is not normal.
As $X=\omega_1\times\omega$, we have $|X|=\omega_1$.
\end{proof}

\section{Additivity of the meager ideal}\label{sec:meager-ideal}

Let $\M$ be the ideal of meager subsets of $\mathbb R$ and let $\add(\M)$
be the least size of a subfamily of $\M$ with nonmeager union. The same
cardinal is obtained from any nonempty Polish space without isolated
points \cite[Theorem~3.15]{CichonKharazishviliWeglorz1995}.

\subsection{Preliminaries}\label{subsec:oscillation-preliminaries}

In this subsection, we review Moore's lower trace function, the related oscillation theory, and some of its basic properties.

We fix, once and for all, a $C$-sequence, that is, a sequence $\langle C_\beta:\beta<\omega_1\rangle$ such that:
\begin{itemize}
  \item $C_0=\emptyset$;
  \item $C_{\beta+1}=\{0, \beta\}$ for every $\beta<\omega_1$; and
  \item $0\in C_\beta\subseteq\beta$ is unbounded in $\beta$ and has order type $\omega$ for every limit $\beta<\omega_1$.
\end{itemize}
Thus for all countable ordinals $\gamma$ and $\beta$ with $\gamma<\beta$, the intersection
$C_\beta\cap\gamma$ is finite.

Now we define Moore's lower trace function.
\begin{definition}[Lower trace {\cite[Definition~2.3]{Moore}}]
For $\xi\leq\alpha<\omega_1$, the lower trace $L(\xi,\alpha)$ is
a finite subset of $\xi$ defined by recursion on $\alpha$.

\begin{itemize}
  \item If $\xi=0$ or $\xi=\alpha$, then $L(\xi,\alpha)=\emptyset$.
  \item If $0<\xi<\alpha$,
  \[
    L(\xi,\alpha)=\bigl(L(\xi,\min(C_\alpha\setminus\xi))\cup\{\max(C_\alpha\cap\xi)\}\bigr)\setminus \max(C_\alpha\cap\xi).
  \]
\end{itemize}
\end{definition}

For a set $F$ of ordinals and an ordinal $\delta$, we write $F<\delta$
if $\xi<\delta$ for every $\xi\in F$.

\begin{lemma}[{\cite[Facts~1 and~2]{Moore}}]\label{lem:lower-traces}
The lower trace satisfies the following properties.
\begin{enumerate}[label=(\roman*)]
\item\label{item:trace-finite}
For $0<\xi<\alpha<\omega_1$, the lower trace $L(\xi,\alpha)$ is nonempty
and finite.
\item\label{item:trace-concat}
If $0<\xi<\gamma\leq\alpha<\omega_1$ and
$L(\gamma,\alpha)<\min L(\xi,\gamma)$, then
\[
L(\xi,\alpha)=L(\xi,\gamma)\cup L(\gamma,\alpha).
\]
\item\label{item:trace-limit}
If $\alpha<\omega_1$ is a limit ordinal, then for every
$\delta<\alpha$ there exists $\eta<\alpha$ such that
$\delta<\min L(\xi,\alpha)$ whenever $\eta<\xi<\alpha$.
\end{enumerate}
\end{lemma}

As noted in Remark~2.4 of \cite{Moore}, if $\gamma<\alpha<\omega_1$
and $\gamma$ is a limit ordinal, the hypothesis of
\ref{item:trace-concat} holds for all $\xi$ sufficiently close to
$\gamma$ from below. Choose $\delta<\gamma$ with $L(\gamma,\alpha)<\delta$
and apply \ref{item:trace-limit} at $\gamma$ with this $\delta$.

Moore establishes the following result in the proof of Proposition~7.13 of \cite{Moore}.
We provide a standalone proof for the convenience of the reader.

\begin{lemma}\label{lem:countable-trace-restrictions}
For each $\gamma<\omega_1$ the set
$\{L(\cdot,\alpha)\restr\gamma:\gamma\leq\alpha<\omega_1\}$ is countable.
\end{lemma}

\begin{proof}
For each $\gamma<\omega_1$, write $\mathcal L_\gamma=\{L(\cdot,\alpha)\restr\gamma:\gamma\leq\alpha<\omega_1\}$.
We show by induction on $\gamma$ that $\mathcal L_\gamma$ is countable.

For $\gamma=0$, we have $\mathcal L_0=\{\emptyset\}$, which is countable.

Suppose $\gamma=\delta+1$ and $\mathcal L_\delta$ is countable.
Notice that
\begin{align*}
\mathcal L_{\delta+1}
  &= \bigl\{L(\cdot,\alpha)\restr(\delta+1) :
       \delta+1\leq\alpha<\omega_1\bigr\}\\
  &= \Bigl\{\bigl(L(\cdot,\alpha)\restr\delta\bigr)
       \cup \bigl\{(\delta,L(\delta,\alpha))\bigr\} :
       \delta+1\leq\alpha<\omega_1\Bigr\}\\
  &\subseteq \bigl\{s^\frown(F) :
       s\in\mathcal L_\delta,\ F\in[\delta]^{<\omega}\bigr\},
\end{align*}
and the latter is countable, so $\mathcal L_{\delta+1}$ is countable.

Now let $\gamma$ be a limit ordinal and assume that $\mathcal L_\delta$
is countable for each $\delta<\gamma$. For each $\alpha$ with
$\gamma\leq\alpha<\omega_1$, put $F_\alpha=L(\gamma,\alpha)$ and choose
$\theta_\alpha<\gamma$ with $F_\alpha<\theta_\alpha$.
By Lemma~\ref{lem:lower-traces}\ref{item:trace-limit}, choose $\eta_\alpha<\gamma$
such that $\theta_\alpha<\min L(\xi,\gamma)$ whenever $\eta_\alpha<\xi<\gamma$.
Lemma~\ref{lem:lower-traces}\ref{item:trace-concat} then gives
\[
L(\xi,\alpha)=L(\xi,\gamma)\cup F_\alpha
\qquad(\eta_\alpha<\xi<\gamma).
\]
Put $s_\alpha=L(\cdot,\alpha)\restr(\eta_\alpha+1)$. Then
\begin{align*}
\mathcal L_\gamma
  &= \bigl\{L(\cdot,\alpha)\restr\gamma : \gamma\leq\alpha<\omega_1\bigr\}\\
  &= \Bigl\{s_\alpha\cup\bigl(L(\xi,\gamma)\cup F_\alpha\bigr)_{\eta_\alpha<\xi<\gamma} :
       \gamma\leq\alpha<\omega_1\Bigr\}\\
  &\subseteq \bigcup_{\eta<\gamma}
       \Bigl\{s\cup\bigl(L(\xi,\gamma)\cup F\bigr)_{\eta<\xi<\gamma} :
       s\in\mathcal L_{\eta+1},\ F\in[\gamma]^{<\omega}\Bigr\}.
\end{align*}
For each $\eta<\gamma$, we have $\eta+1<\gamma$, so $\mathcal L_{\eta+1}$ is
countable by induction. Since $[\gamma]^{<\omega}$ is countable, the right-hand
side is a countable union of countable sets. Hence $\mathcal L_\gamma$ is countable.
\end{proof}

\begin{definition}[Maximal weight {\cite[Definition~2.6]{Moore}}]
For $\xi\leq\alpha<\omega_1$, the maximal weight $\varrho_1(\xi,\alpha)$
is a natural number defined by recursion on $\alpha$.
\begin{itemize}
  \item If $\xi=\alpha$, then $\varrho_1(\xi,\alpha)=0$.
  \item If $\xi<\alpha$, set
  \[
    \varrho_1(\xi,\alpha)=
    \max\bigl(|C_\alpha\cap\xi|,\varrho_1(\xi,\min(C_\alpha\setminus\xi))\bigr).
  \]
\end{itemize}
For each $\alpha<\omega_1$, define $e_\alpha:\alpha\to\omega$ by
$e_\alpha(\xi)=\varrho_1(\xi,\alpha)$ for $\xi<\alpha$.
\end{definition}

\begin{lemma}[{\cite[Fact~3]{Moore}}]\label{lem:coherent-weights}
For every $\alpha<\omega_1$, the function $e_\alpha$ is finite-to-one, and the sequence $\langle e_\alpha:\alpha<\omega_1\rangle$ is coherent, meaning
that for every $\alpha\leq\beta<\omega_1$,
\[
  \{\xi<\alpha:e_\alpha(\xi)\neq e_\beta(\xi)\}
  \text{ is finite}.
\]
\end{lemma}

\begin{definition}[Oscillation {\cite[Definitions~4.1 and~4.2]{Moore}}]
For $\xi<\alpha<\omega_1$, the integer $\osc(\xi,\alpha)$ counts
consecutive pairs $\eta<\theta$ in $L(\xi,\alpha)$ such that
$e_\xi(\eta)\leq e_\alpha(\eta)$ and $e_\xi(\theta)>e_\alpha(\theta)$.

More precisely, let $F=L(\xi,\alpha)$. If $F$ is nonempty, write $\theta^-$
for the predecessor in $F$ of each $\theta\in F\setminus\{\min F\}$ and set
\[
\Osc(\xi,\alpha)=
\bigl\{\theta\in F\setminus\{\min F\}:
  e_\xi(\theta^-)\leq e_\alpha(\theta^-)\text{ and }e_\xi(\theta)>e_\alpha(\theta)\bigr\}.
\]
If $F$ is empty, set $\Osc(\xi,\alpha)=\emptyset$. In both cases,
$\osc(\xi,\alpha)=|\Osc(\xi,\alpha)|$.
\end{definition}

The decomposition of oscillation sets used below also appears in the
proof of Moore's oscillation theorem \cite[Theorem~4.3]{Moore}.
We give the details for the reader's convenience.

\begin{lemma}\label{lem:osc-bounded}
If $\alpha\leq\beta<\omega_1$ and $\alpha$ is a limit ordinal,
there exist $\eta<\alpha$ and $M<\omega$ such that for every $\xi$ with $\eta<\xi<\alpha$,
\[
|\osc(\xi,\beta)-\osc(\xi,\alpha)|\leq M.
\]
\end{lemma}

\begin{proof}
The set
$F=L(\alpha,\beta)\cup\{\xi<\alpha:e_\alpha(\xi)\ne e_\beta(\xi)\}$
is a finite subset of $\alpha$ by the definition of the lower trace
and Lemma~\ref{lem:coherent-weights}.
Choose $\delta<\alpha$ with $F<\delta$.

By Lemma~\ref{lem:lower-traces}\ref{item:trace-limit}, there exists
$\eta<\alpha$ such that $\delta<\min L(\xi,\alpha)$ whenever $\eta<\xi<\alpha$.
Fix $\xi$ with $\eta<\xi<\alpha$. Since $L(\alpha,\beta)<\delta$,
Lemma~\ref{lem:lower-traces}\ref{item:trace-concat} gives
\[
L(\xi,\beta)=L(\alpha,\beta)\cup L(\xi,\alpha).
\]
Since $L(\alpha,\beta)<\delta<\min L(\xi,\alpha)$, the set
$L(\xi,\alpha)$ is a nonempty final segment of $L(\xi,\beta)$.
Thus, for each $\theta\in L(\xi,\alpha)\setminus\{\min L(\xi,\alpha)\}$,
its predecessor $\theta^-$ in $L(\xi,\alpha)$ is also its predecessor
in $L(\xi,\beta)$. Since $\delta<\theta^-<\theta$, the choice of $\delta$
gives $e_\alpha(\theta^-)=e_\beta(\theta^-)$ and
$e_\alpha(\theta)=e_\beta(\theta)$.
Thus $\theta\in\Osc(\xi,\alpha)$ if and only if $\theta\in\Osc(\xi,\beta)$.

It follows that $\Osc(\xi,\alpha)\subseteq\Osc(\xi,\beta)$ and that
\[
\Osc(\xi,\beta)\setminus\Osc(\xi,\alpha)
\subseteq
\bigl(L(\xi,\beta)\setminus\{\min L(\xi,\beta)\}\bigr)
\setminus
\bigl(L(\xi,\alpha)\setminus\{\min L(\xi,\alpha)\}\bigr).
\]
Since $L(\xi,\beta)$ is the disjoint union of $L(\alpha,\beta)$ and
$L(\xi,\alpha)$, the set on the right has cardinality
\[
(|L(\xi,\beta)|-1)-(|L(\xi,\alpha)|-1)=|L(\alpha,\beta)|.
\]
Therefore
\[
0\leq \osc(\xi,\beta)-\osc(\xi,\alpha)\leq |L(\alpha,\beta)|.
\]
Thus $M=|L(\alpha,\beta)|$ works for all $\xi$ with $\eta<\xi<\alpha$.
\end{proof}

\begin{theorem}[Moore {\cite[Theorem~4.3]{Moore}}]\label{thm:moore-oscillation}
Let $k,\ell,n$ be positive integers. Let $\mathcal A$ and $\mathcal B$
be uncountable families of pairwise disjoint $k$-element and
$\ell$-element subsets of $\omega_1$, respectively. Then there exist
$a\in\mathcal A$ and $b_m\in\mathcal B$ for $m<n$ such that
$a<\min b_m$ for every $m<n$ and
\[
\osc(a(i),b_m(j))=\osc(a(i),b_0(j))+m
\qquad(i<k,\ j<\ell,\ m<n),
\]
where $a(i)$ and $b_m(j)$ denote the elements in increasing order.
\end{theorem}

Let $\T=\mathbb R/\mathbb Z$ be the additive quotient group with the
quotient topology. Equip each finite power $\T^r$ with the product topology.

\begin{theorem}[Kronecker {\cite[Theorem~6.3]{Travaglini}}]
Let $r\geq 1$ be an integer and let $a_1,\ldots,a_r\in\mathbb R$.
If $1,a_1,\ldots,a_r$ are linearly independent over $\mathbb Q$, then
\[
\{j(a_1+\mathbb Z,\ldots,a_r+\mathbb Z):j<\omega\} \text{ is dense in } \T^r.
\]
\end{theorem}

\subsection{Oscillation columns}

We define two families of functions $\langle p_\alpha:\alpha<\omega_1\rangle$
and $\langle q_\alpha:\alpha<\omega_1\rangle$ with values in the circle
group $\T=\mathbb R/\mathbb Z$. Their properties will be used to derive
$\mathsf{TG}$ from $\add(\M)=\aleph_1$ in Proposition~\ref{prop:add-hfd}.
The definitions use Moore's oscillation function $\osc$ from
Subsection~\ref{subsec:oscillation-preliminaries}.

We fix, once and for all, $v=(s,t)\in\T^2$ such that $\{jv:j<\omega\}$ is dense in $\T^2$.
By Kronecker's theorem, we may take $s=\sqrt{2}+\mathbb Z$ and
$t=\sqrt{3}+\mathbb Z$, since $1,\sqrt{2},\sqrt{3}$ are linearly independent
over $\mathbb Q$.

\begin{definition}
For each $\alpha<\omega_1$, define $p_\alpha,q_\alpha:\alpha\to\T$ by
\[
p_\alpha(\xi)=\osc(\xi,\alpha)s,
\qquad
q_\alpha(\xi)=\osc(\xi,\alpha)t
\qquad(\xi<\alpha).
\]
\end{definition}

\begin{lemma}\label{lem:osc-open-set}
For every uncountable $B\subseteq\omega_1$ and every nonempty open
set $O\subseteq\T^2$, there exists
$\gamma<\omega_1$ such that for every countable
$\alpha\geq\gamma$, the set $(p_\alpha,q_\alpha)[B\cap\gamma]$ meets $O$.
\end{lemma}

\begin{proof}
Fix an uncountable $B\subseteq\omega_1$ and a nonempty open
set $O\subseteq\T^2$. If no such $\gamma$
exists, choose $\theta_\rho$, $\alpha_\rho$, and $\xi_\rho$ for $\rho<\omega_1$ recursively such that, for every $\rho<\omega_1$:
\begin{enumerate}[label=(\roman*)]
  \item $\theta_\rho\leq\alpha_\rho<\xi_\rho$;
  \item $\xi_\eta<\theta_\rho$ for $\eta<\rho$;
  \item $\xi_\rho\in B$;
  \item $(p_{\alpha_\rho},q_{\alpha_\rho})[B\cap\theta_\rho]\cap O=\emptyset$.
\end{enumerate}

To see that this is possible, suppose $\theta_\eta$, $\alpha_\eta$, and $\xi_\eta$ have been chosen for all $\eta<\rho$.
Let $\theta_\rho=\sup_{\eta<\rho}(\xi_\eta+1)$, so (ii) is satisfied.
By the contradiction hypothesis, there exists $\alpha_\rho\geq\theta_\rho$ such that
$(p_{\alpha_\rho},q_{\alpha_\rho})[B\cap\theta_\rho]\cap O=\emptyset$, satisfying (iv).
Since $B$ is uncountable, there exists $\xi_\rho\in B$ with $\xi_\rho>\alpha_\rho$, satisfying (i) and (iii).
This completes the recursive construction.

Notice that, if $\eta<\rho<\omega_1$, then
\[
  \theta_\eta\leq\alpha_\eta<\xi_\eta<\theta_\rho\leq\alpha_\rho<\xi_\rho.
\]
Thus, in particular, all three transfinite sequences are strictly increasing.

Let $B'=\{\xi_\rho:\rho<\omega_1\}$ and
$H=\{\alpha_\rho:\rho<\omega_1\}$. Both sets are uncountable.

Since $\{jv:j<\omega\}$ is dense in $\T^2$, for each $w\in\T^2$
there exists $j<\omega$ such that $w+jv\in O$. Thus, $\bigcup_{j<\omega}(O-jv)=\T^2$.
By compactness, there exists $m\geq 1$
with
\[\T^2=\bigcup_{j<m}(O-jv).
\]

Set $\mathcal A=\{\{\xi\}:\xi\in B'\}$ and $\mathcal B=\{\{\alpha\}:\alpha\in H\}$.
Both $\mathcal A$ and $\mathcal B$ are uncountable. Apply Theorem~\ref{thm:moore-oscillation}
to $\mathcal A$ and $\mathcal B$ with $k=\ell=1$ and $n=m$.
There exist $\xi\in B'$ and
$\alpha_j\in H$ for $j<m$, all above $\xi$, with
\[
  \osc(\xi,\alpha_j)=\osc(\xi,\alpha_0)+j \qquad(\forall j<m).
\]
Put
$w=\osc(\xi,\alpha_0)v$. Since $\bigcup_{j<m}(O-jv)=\T^2$, there exists $j<m$ such that $w\in O-jv$. For this $j$,
\[
(p_{\alpha_j}(\xi),q_{\alpha_j}(\xi))
=\bigl(\osc(\xi,\alpha_j)s,\osc(\xi,\alpha_j)t\bigr)
=\osc(\xi,\alpha_j)v=w+jv\in O.
\]

Fix $\mu, \rho<\omega_1$ such that $\xi=\xi_\mu$ and $\alpha_j=\alpha_\rho$. Since
$\xi_\mu<\alpha_\rho$, we have $\mu<\rho$ and hence
$\xi_\mu\in B\cap\theta_\rho$. This contradicts the choice of
$\alpha_\rho$.
\end{proof}

\begin{corollary}\label{cor:osc-density}
For every uncountable $B\subseteq\omega_1$ there exists
$\gamma<\omega_1$ such that, for every $\alpha$ such that $\gamma\leq\alpha<\omega_1$,
the set $(p_\alpha,q_\alpha)[B\cap\gamma]$ is dense in $\T^2$.
\end{corollary}

\begin{proof}
Fix an uncountable $B\subseteq\omega_1$
and a countable base $\mathcal U$ of nonempty open sets in $\T^2$.
For each $O\in\mathcal U$, take $\gamma_O$ as in
Lemma~\ref{lem:osc-open-set} and set
$\gamma=\sup\{\gamma_O:O\in\mathcal U\}<\omega_1$.
If $\gamma\leq\alpha<\omega_1$, then for each $O\in\mathcal U$
the set $(p_\alpha,q_\alpha)[B\cap\gamma_O]$ meets $O$
and is contained in $(p_\alpha,q_\alpha)[B\cap\gamma]$.
Thus $(p_\alpha,q_\alpha)[B\cap\gamma]$ is dense in $\T^2$.
\end{proof}

\begin{lemma}\label{lem:osc}
For each $\gamma<\omega_1$ the set
$\{(e_\alpha\restr\gamma,p_\alpha\restr\gamma,q_\alpha\restr\gamma):
  \gamma\leq\alpha<\omega_1\}$
is countable.
\end{lemma}

\begin{proof}
Fix $\gamma<\omega_1$. For each $\gamma\leq\alpha<\omega_1$, put
$\ell_\alpha=L(\cdot,\alpha)\restr\gamma$.
By coherence, each $e_\alpha\restr\gamma$ is a finite modification of $e_\gamma$, so
$\{e_\alpha\restr\gamma:\gamma\leq\alpha<\omega_1\}$ is countable.
Also, by Lemma~\ref{lem:countable-trace-restrictions}, $\{\ell_\alpha:\gamma\leq\alpha<\omega_1\}$ is countable.

For $\xi<\gamma$, $e:\gamma\to\omega$, and $F\in[\xi]^{<\omega}$, put
\[
N_\xi(e,F)=\left|\left\{(\eta,\theta)\in F^2 :
  \begin{array}{@{}l@{}}
    \eta<\theta,\quad F\cap(\eta,\theta)=\emptyset,\\
    e_\xi(\eta)\leq e(\eta),\quad e_\xi(\theta)>e(\theta)
  \end{array}
\right\}\right|.
\]
By the definition of oscillation, for every $\gamma\leq\alpha<\omega_1$
and $\xi<\gamma$ we have
\begin{align*}
\osc(\xi,\alpha) &= N_\xi(e_\alpha\restr\gamma,\ell_\alpha(\xi)),\\
(p_\alpha(\xi),q_\alpha(\xi)) &= N_\xi(e_\alpha\restr\gamma,\ell_\alpha(\xi))v.
\end{align*}
Now, the set of triples from the statement is countable, since it is the image of the countable set
$\{(e_\alpha\restr\gamma,\ell_\alpha):\gamma\leq\alpha<\omega_1\}$ under the map
\[
(e,\ell)\longmapsto\Bigl(e,
  \bigl(N_\xi(e,\ell(\xi))s\bigr)_{\xi<\gamma},
  \bigl(N_\xi(e,\ell(\xi))t\bigr)_{\xi<\gamma}\Bigr).
\]
\end{proof}

\subsection{Guessing modulo local ideals}

Assume $\add(\M)=\aleph_1$.
Since $\T$ is compact, there exists a collection $\mathcal K$ of
$\aleph_1$ nonempty compact nowhere dense sets whose union is nonmeager.
Once and for all, we fix the following objects for the rest of this section.
\begin{itemize}
  \item Write $\mathcal K=\{K_\nu:\nu<\omega_1\}$.
  \item Fix a countable dense set $D\subseteq\T$.
  \item For each $\alpha<\omega_1$, let
  $\mathcal R_\alpha=\{K_\nu+r:\nu\leq\alpha,\ r\in D\}$.
  Enumerate $\mathcal R_\alpha$ as $\langle K'_{\alpha,n}:n<\omega\rangle$ with repetitions allowed.
  \item Let $K_{\alpha,n}=\bigcup_{m\leq n}K'_{\alpha,m}$, so that $\langle K_{\alpha,n}:n<\omega\rangle$ is an increasing sequence of compact nowhere dense sets whose union is $\bigcup\mathcal R_\alpha$.
  \item Recall that $s$ and $t$ are the coordinates of the fixed pair $v=(s,t)\in\T^2$ used to define the functions $p_\alpha$ and $q_\alpha$ from the previous subsection.
  \item Let $\mathbb Zs=\{ks:k\in\mathbb Z\}$ be the subgroup of $\T$
generated by $s$.
  \item $\langle x_\alpha: \alpha<\omega_1\rangle$ is a sequence of points in $\T$ such that, for every $\alpha<\omega_1$,
  \[
  x_\alpha\in \T\setminus\bigcup_{\beta<\alpha}(x_\beta+\mathbb Zs).
  \]
  Such a sequence is easily recursively constructed. Notice that if $\alpha\neq \beta$ are countable ordinals, then $x_\alpha+\mathbb Zs$ and $x_\beta+\mathbb Zs$ are distinct cosets of $\mathbb Zs$ in $\T$.
\end{itemize}

We will use the standard metric on $\T$, that is, the metric $d:\T\times\T\to[0,1/2]$ defined by
\[
d(x+\mathbb Z,y+\mathbb Z)=\min_{k\in\mathbb Z}|x-y-k|
\qquad(x,y\in\mathbb R).
\]
This metric induces the quotient topology on $\T$ and is invariant under translations, that is, $d(x+z,y+z)=d(x,y)$ for all $x,y,z\in\T$.

\begin{definition}\label{def:sets}
For each $\alpha<\omega_1$, define
\[
A_\alpha=\left\{\xi<\alpha:\exists n<\omega\, \Big[
  d(p_\alpha(\xi),x_\alpha)<\frac{1}{2^n}\text{ and }
 d(q_\alpha(\xi),K_{\alpha,n})<\frac{1}{2^{e_\alpha(\xi)}}\Big]\right\}.
\]
\end{definition}

\begin{proposition}\label{prop:dense-guessing}
For every uncountable $B\subseteq\omega_1$, the set
$q_\alpha[A_\alpha\cap B]$ is dense in $\T$ for all
sufficiently large $\alpha<\omega_1$.
That is:
\[
\forall B\in[\omega_1]^{\aleph_1}\ \exists\gamma_B<\omega_1\
  \forall\alpha\in[\gamma_B,\omega_1)\ (q_\alpha[A_\alpha\cap B]\text{ is dense in }\T).
\]
\end{proposition}

\begin{proof}
Fix an uncountable set $B\subseteq\omega_1$. Using Corollary~\ref{cor:osc-density}, fix $\gamma \in \omega_1$ such that for every $\alpha\geq\gamma$, the set $(p_\alpha,q_\alpha)[B\cap \gamma]$ is dense in $\T^2$. Let $\mathcal U$ be a countable base of nonempty open sets
in $\T$.
For each triple $(e,p,q) \in \{(e_\alpha\restr\gamma,p_\alpha\restr\gamma,q_\alpha\restr\gamma):
  \gamma\leq\alpha<\omega_1\}$, each
$U\in\mathcal U$, and each $m<\omega$, let
\[
O(e,p,q,U,m)=
\bigcup\left\{B\Big(q(\xi),\frac{1}{2^{e(\xi)}}\Big):\xi\in B\cap\gamma,\,p(\xi)\in U,\,e(\xi)\geq m\right\}
 ,
\]
where $B(y,r)$ is the open ball of radius $r$ centered at $y$ in the metric space $(\T,d)$.
Let $E=\{(e_\alpha\restr\gamma,p_\alpha\restr\gamma,q_\alpha\restr\gamma):
  \gamma\leq\alpha<\omega_1\}$ and
\[\mathcal O=\{O(e,p,q,U,m):(e,p,q)\in E,\,U\in\mathcal U,\,m<\omega\}.
\]
By Lemma~\ref{lem:osc}, $\mathcal O$ is countable.

Each $O(e,p,q,U,m)$ is clearly open.
It is also dense: for any nonempty open
$V\subseteq\T$, the dense set $(p,q)[B\cap\gamma]$ meets
$U\times V$ in infinitely many points, so
$I=\{\xi\in B\cap\gamma:(p(\xi),q(\xi))\in U\times V\}$ is infinite.
Since $e$ is finite-to-one, the set $F=\{\xi<\gamma:e(\xi)<m\}$
is finite.
Fix $\xi\in I\setminus F$. Then $q(\xi)\in V$, and
since $p(\xi)\in U$ and $e(\xi)\geq m$,
$q(\xi)\in O(e,p,q,U,m)\cap V$.

Thus,
\[
G=\bigcap_{O\in\mathcal O}\bigcap_{r\in D}(O-r)\text{ is comeager in }\T.
\]
Since $\bigcup_{\nu<\omega_1}K_\nu$ is nonmeager, it intersects $G$.
Fix $\nu<\omega_1$ and $z\in K_\nu\cap G$.

Set $\gamma_B=\max\{\nu,\gamma\}$ and fix $\alpha\geq\gamma_B$.
We show that $q_\alpha[A_\alpha\cap B]$ is dense in $\T$ by showing that the dense set $z+D$ is contained in $\cl(q_\alpha[A_\alpha\cap B])$.

Let $r\in D$. Choose $n$
such that $z+r\in K_{\alpha,n}$, and choose
$U\in\mathcal U$ contained in $B(x_\alpha,2^{-n})$.
Let $(e,p,q)=(e_\alpha\restr\gamma,p_\alpha\restr\gamma,q_\alpha\restr\gamma)$. For each $m<\omega$, since $z+r\in O(e,p,q,U,m)$, there exists $\xi\in B\cap\gamma$ with
$p_\alpha(\xi)\in U$, $e_\alpha(\xi)\geq m$, and
\[
d(q_\alpha(\xi),K_{\alpha,n})
 \leq d(q_\alpha(\xi),z+r)
 < \frac{1}{2^{e_\alpha(\xi)}}\leq \frac{1}{2^{m}}.
\]
Since $p_\alpha(\xi)\in U$, we have $d(p_\alpha(\xi),x_\alpha)<2^{-n}$.
The two inequalities show that $n$ witnesses $\xi\in A_\alpha$ (see
Definition~\ref{def:sets}). Thus, for every $m<\omega$, there exists
$\xi\in A_\alpha\cap B$ with $d(q_\alpha(\xi),z+r)<2^{-m}$.
It follows that $z+r\in\cl(q_\alpha[A_\alpha\cap B])$. Since $r$ was
arbitrary, $z+D\subseteq\cl(q_\alpha[A_\alpha\cap B])$.
\end{proof}

\begin{definition}\label{def:local-ideal}
For each limit ordinal $\delta<\omega_1$, let
\[
\mathcal I_\delta=
\{E\subseteq\delta:\exists\eta<\delta\
  [q_\delta[E\setminus(\eta+1)]\text{ is nowhere dense in }\T]\}.
\]
\end{definition}
Notice that each $\mathcal I_\delta$ is an ideal on $\delta$ containing all bounded subsets of $\delta$.
We admit improper ideals, that is, we do not require that $\delta\notin\mathcal I_\delta$.

\begin{lemma}\label{lem:local-positive}
For every uncountable set $B\subseteq\omega_1$ there exists a club $C$
of limit ordinals such that $A_\delta\cap B\notin\mathcal I_\delta$
for every $\delta\in C$.
\end{lemma}

\begin{proof}
Fix an uncountable set $B\subseteq\omega_1$. For each $\eta<\omega_1$,
the set $B\setminus(\eta+1)$ is uncountable.
By Proposition~\ref{prop:dense-guessing}, choose $h(\eta)<\omega_1$ such that, for every ordinal $\alpha$ with $h(\eta)\leq\alpha<\omega_1$,
\[
q_\alpha[(A_\alpha\cap B)\setminus(\eta+1)]\text{ is dense in }\T.
\]
Let $C=\{\delta<\omega_1:\delta \text{ is a limit ordinal and }h[\delta]\subseteq\delta\}$, which is a club. For each $\delta\in C$ and
$\eta<\delta$, the image
$q_\delta[(A_\delta\cap B)\setminus(\eta+1)]$ is dense in $\T$, so $A_\delta\cap B\notin\mathcal I_\delta$.
\end{proof}

\begin{lemma}\label{lem:local-small}
If $\alpha<\beta<\omega_1$ and $\alpha$ is a limit ordinal, then
$A_\alpha\cap A_\beta\in\mathcal I_\alpha$.
\end{lemma}

\begin{proof}
By Lemma~\ref{lem:osc-bounded}, fix $\eta<\alpha$ and $M\in\omega$
such that for every $\xi$ with $\eta<\xi<\alpha$,
$|\osc(\xi,\beta)-\osc(\xi,\alpha)|\leq M$.

Since $x_\beta\notin x_\alpha+\mathbb Zs$, the distance
$d(x_\beta,x_\alpha+ks)$ is positive for every $k\in\mathbb Z$.
Thus:
\[
a:=\min\{d(x_\beta,x_\alpha+ks):k\in\mathbb Z,\ |k|\leq M\}>0.
\]
Fix $N\in\omega$ with $2\cdot 2^{-N}<a$ and let
$E=(A_\alpha\cap A_\beta)\setminus(\eta+1)$. Put
\[
F=K_{\alpha,N}\cup
 \bigcup_{\substack{\ell\in\mathbb Z\\ |\ell|\leq M}}(K_{\beta,N}-\ell t).
\]

\begin{claim}
For every $\xi\in E$,
$d(q_\alpha(\xi),F)<\max\{2^{-e_\alpha(\xi)},2^{-e_\beta(\xi)}\}$.
\end{claim}

\begin{proof}[Proof of the claim]
Fix $\xi\in E$ and set $k=\osc(\xi,\beta)-\osc(\xi,\alpha)$, so that
$|k|\leq M$. Choose witnesses $n_\alpha,n_\beta$ for
$\xi\in A_\alpha\cap A_\beta$ as in Definition~\ref{def:sets}.
Since $p_\beta(\xi)=p_\alpha(\xi)+ks$, the translation invariance of $d$ and the
first inequality in Definition~\ref{def:sets} give
\[
a\leq d(x_\beta,x_\alpha+ks)<2^{-n_\alpha}+2^{-n_\beta}.
\]
Thus at least one of $n_\alpha,n_\beta$ is less than $N$, since
$2\cdot 2^{-N}<a$.

If $n_\alpha<N$, then $K_{\alpha,n_\alpha}\subseteq F$, so the second
inequality in Definition~\ref{def:sets} gives
$d(q_\alpha(\xi),F)<2^{-e_\alpha(\xi)}$.
If $n_\beta<N$, then $K_{\beta,n_\beta}-kt\subseteq K_{\beta,N}-kt\subseteq F$.
Since $q_\beta(\xi)=q_\alpha(\xi)+kt$, the translation invariance of $d$ and the same
inequality give
\[
d(q_\alpha(\xi),F)
\leq d(q_\alpha(\xi),K_{\beta,n_\beta}-kt)
= d(q_\beta(\xi),K_{\beta,n_\beta})
<2^{-e_\beta(\xi)}.
\]
\end{proof}

The set $F$ is compact nowhere dense since it is a finite union of
compact nowhere dense sets. Fix $r>0$ and choose $m\in\omega$ with
$2^{-m}\leq r$. By the claim, if $\xi\in E$ and $d(q_\alpha(\xi),F)\geq r$,
then $e_\alpha(\xi)<m$ or $e_\beta(\xi)<m$. Since both maps are finite-to-one,
the set $\{\xi\in E:d(q_\alpha(\xi),F)\geq r\}$ is finite.
Consequently all accumulation points of $q_\alpha[E]$ lie in $F$. It follows that $\cl(q_\alpha[E])\subseteq F\cup q_\alpha[E]$, which is a meager set. Since $\T$ is
compact Hausdorff, by Baire's category theorem, this
closure has empty interior, so, by Definition~\ref{def:local-ideal}, $A_\alpha\cap A_\beta\in\mathcal I_\alpha$.
\end{proof}

\begin{proposition}\label{prop:add-hfd}
If $\add(\M)=\aleph_1$, then $\mathsf{TG}$ holds.
\end{proposition}

\begin{proof}
Let $S=E^{\omega_1}_\omega$ and let $\vec A=\langle A_\delta:\delta\in S\rangle$
be the sequence from Definition~\ref{def:sets} restricted to $S$.
By Corollary~\ref{cor:nonreflection}, $S$ satisfies
clause~(\ref{item:stationarity}) of
Definition~\ref{def:abstract-hypothesis}.

Fix an uncountable set $B\subseteq\omega_1$.
Let $C$ be a club as in Lemma~\ref{lem:local-positive}. For each $\delta\in S\cap C$,
$A_\delta\cap B\notin\mathcal I_\delta$. If $E\subseteq A_\delta$
belongs to $\J_{\delta,\vec A}$, there exist
$\gamma<\delta$ and a finite $F\subseteq S\setminus(\delta+1)$ such that
\[
  E\subseteq (\gamma+1)\cup\bigcup_{\eta\in F}(A_\delta\cap A_\eta).
\]
The bounded set $\gamma+1$ belongs to $\mathcal I_\delta$, and each
$A_\delta\cap A_\eta$ belongs to $\mathcal I_\delta$ by
Lemma~\ref{lem:local-small}. Thus $E\in\mathcal I_\delta$.
It follows that $A_\delta\cap B\notin\J_{\delta,\vec A}$ for every
$\delta\in S\cap C$. Since $B$ was arbitrary,
$(S,\vec A)$ witnesses $\mathsf{TG}$.
\end{proof}

\begin{proof}[Proof of Theorem~\ref{thm:add-dowker}]
By Propositions~\ref{prop:add-hfd} and~\ref{prop:tg-hfd-equivalence},
there is an $\mathrm{HFD}_w$ matrix on $\omega_1\times\omega_1$.
Theorem~\ref{thm:hfd-dowker} gives the required space.
\end{proof}

\section{A Dowker \texorpdfstring{$P$}{P}-space from minimal walks}\label{sec:p-space}

In this section, we prove Theorem~\ref{thm:main} by constructing a Dowker $P$-space of cardinality $\aleph_2$ in $\ZFC$.

Following the notation of \cite{TodorcevicWalks}, we fix the following $C$-sequence for the rest of this section.

\begin{definition}
Choose $\langle C_\nu:\nu<\omega_2\rangle$ as follows.
\begin{itemize}
  \item $C_0=\varnothing$.
  \item If $\nu=\xi+1$, put $C_\nu=\{\xi\}$.
  \item If $\nu$ is a nonzero limit ordinal, use
    Corollary~\ref{cor:nonreflection} to choose a club $C_\nu$ in $\nu$ such that
    $C_\nu\subseteq\nu\setminus E^{\omega_2}_{\omega_1}$.
\end{itemize}
Thus, for every limit ordinal $\nu<\omega_2$, the set $C_\nu$ \emph{avoids}
$E^{\omega_2}_{\omega_1}$.
\end{definition}

\begin{definition}
The integer $\rho_2(\alpha, \beta)\in \omega$ is recursively defined for $\alpha\leq \beta<\omega_2$ as follows:
\begin{itemize}
    \item $\rho_2(\alpha,\alpha)=0$,
    \item if $\alpha<\beta$, then $\rho_2(\alpha,\beta)=1+\rho_2(\alpha,\min(C_\beta\setminus\alpha))$.
\end{itemize}
\end{definition}

The following appears implicit in \cite[Section~8.2]{TodorcevicWalks}.
We prove it for the convenience of the reader.

\begin{proposition}\label{prop:walk-factor}
Let $\delta\in E^{\omega_2}_{\omega_1}$ and $\delta\leq\eta<\omega_2$.
There exists $\gamma<\delta$ such that for every $\gamma\leq\xi\leq\delta$, $\rho_2(\xi,\eta)=\rho_2(\delta,\eta)+\rho_2(\xi,\delta)$.
\end{proposition}

\begin{proof}
Fix $\delta\in E^{\omega_2}_{\omega_1}$ and proceed by induction on $\eta$.
If $\eta=\delta$, take $\gamma=0$ since $\rho_2(\delta,\delta)=0$.

Suppose $\delta<\eta$ and let $\eta'=\min(C_\eta\setminus\delta)$ be the first
step of the minimal walk from $\eta$ to $\delta$. Thus $\delta\leq\eta'<\eta$.

We have $\sup(C_\eta\cap\delta)<\delta$, since $\delta$ is not a limit point of $C_\eta$.

By the induction hypothesis for $\eta'$, choose $\gamma_0<\delta$ such that
$\rho_2(\xi,\eta')=\rho_2(\delta,\eta')+\rho_2(\xi,\delta)$ whenever
$\gamma_0\leq\xi\leq\delta$. Let
$\gamma=\max\{\gamma_0,\sup(C_\eta\cap\delta)+1\}$.
As $\delta$ is a limit ordinal, $\gamma<\delta$.

Now fix $\gamma\leq\xi\leq\delta$. By the choice of $\gamma$, 
$[\xi,\delta)\cap C_\eta=\varnothing$. Hence
$\min(C_\eta\setminus\xi)=\min(C_\eta\setminus\delta)=\eta'$. Thus, by the choice of $\gamma_0$, since $\gamma_0\leq\gamma\leq\xi\leq\delta$, we have
\[
\begin{aligned}
  \rho_2(\xi,\eta)
  &=1+\rho_2(\xi,\eta')\\
  &=1+\rho_2(\delta,\eta')+\rho_2(\xi,\delta)\\
  &=\rho_2(\delta,\eta)+\rho_2(\xi,\delta).
\end{aligned}
\]
\end{proof}

Now we are ready to define our topological space and proceed to prove Theorem~\ref{thm:main}.
\begin{definition}\label{def:space-omega-2}
Let $X=\omega_2\times\mathbb Z$. For $\beta<\omega_2$, write $X_{\leq\beta}=(\beta+1)\times\mathbb Z$ and $X_{>\beta}=(\omega_2\setminus(\beta+1))\times\mathbb Z$.
A set $U\subseteq X$ is \emph{open} if
\[
  \forall (\delta,j)\in U\cap(E^{\omega_2}_{\omega_1}\times\mathbb Z)\;
  \exists\gamma<\delta\;
  \forall\xi\in\delta\setminus\gamma\;
  \left(\xi,j+\rho_2(\xi,\delta)\right)\in U.
\]

For each $(\delta,j)\in X$, define $\mathcal B(\delta,j)$ as
follows.
\begin{itemize}
  \item If $\delta\notin E^{\omega_2}_{\omega_1}$, let
    $\mathcal B(\delta,j)=\{\{(\delta,j)\}\}$.
  \item If $\delta\in E^{\omega_2}_{\omega_1}$, let
    $\mathcal B(\delta,j)=\{G(\delta,j,\gamma):\gamma
    \text{ is a successor ordinal and }\gamma<\delta\}$, where
    \[
      G(\delta,j,\gamma)=\{(\delta,j)\}\cup
      \{(\xi,j+\rho_2(\xi,\delta)):\gamma\leq\xi<\delta\}.
    \]
\end{itemize}
\end{definition}

\begin{lemma}\label{lem:topology}
The open sets defined above form a topology on $X$. Moreover, for each
$(\delta,j)\in X$, the collection $\mathcal B(\delta,j)$ is a local base at
$(\delta,j)$ in this topology.
\end{lemma}

\begin{proof}
We check the topology axioms.
\begin{itemize}[leftmargin=\parindent]
  \item $\emptyset$ is vacuously open. To see that $X$ is open, fix
    $(\delta,j)\in E^{\omega_2}_{\omega_1}\times\mathbb Z$.
    We may take $\gamma=0$, since $\delta>0$ and
    $(\xi,j+\rho_2(\xi,\delta))\in X$ for every $\xi\in\delta$.
  \item
    Let $\mathcal U$ be a collection of open sets.
    Fix
    $(\delta,j)\in (\bigcup\mathcal U)\cap(E^{\omega_2}_{\omega_1}\times\mathbb Z)$.
    Choose $U \in \mathcal U$ with $(\delta,j)\in U$. Since $U$ is open, there
    exists $\gamma<\delta$ such that $(\xi,j+\rho_2(\xi,\delta))\in U$
    for every $\xi\in\delta\setminus\gamma$. As $U\subseteq\bigcup\mathcal U$, the same
    $\gamma$ witnesses the condition for openness of $\bigcup \mathcal U$ at $(\delta,j)$.
  \item Let $U_0$ and $U_1$ be open and fix
    $(\delta,j)\in (U_0\cap U_1)\cap(E^{\omega_2}_{\omega_1}\times\mathbb Z)$.
    For each $i<2$, choose $\gamma_i<\delta$ such that
    $(\xi,j+\rho_2(\xi,\delta))\in U_i$ whenever $\xi\in\delta\setminus\gamma_i$.
    Let $\gamma=\max\{\gamma_0,\gamma_1\}<\delta$.
    If $\xi\in\delta\setminus\gamma$, then $\gamma_0\leq\xi$ and $\gamma_1\leq\xi$,
    so $(\xi,j+\rho_2(\xi,\delta))\in U_0\cap U_1$.
    Thus $U_0\cap U_1$ is open.
\end{itemize}

Fix $(\delta,j)\in X$.
We now verify that $\mathcal B(\delta,j)$ is a local base at $(\delta,j)$.
If $\delta\notin E^{\omega_2}_{\omega_1}$, the singleton $\{(\delta,j)\}$
is open because it has no point whose first coordinate is in
$E^{\omega_2}_{\omega_1}$. Since the singleton is contained in every
open set containing $(\delta,j)$ and since $(\delta,j)\in\{(\delta,j)\}$, $\mathcal B(\delta,j)$ is a local base at $(\delta,j)$.

Now suppose $\delta\in E^{\omega_2}_{\omega_1}$. If $U$ is an open set
containing $(\delta,j)$, choose a successor ordinal $\gamma<\delta$
witnessing openness at $(\delta,j)$. This is possible because $\delta$ is a
limit ordinal and increasing a cutoff preserves the condition for openness.
Then $(\xi,j+\rho_2(\xi,\delta))\in U$ whenever
$\xi\in\delta\setminus\gamma$. Together with $(\delta,j)\in U$, this implies that
$G(\delta,j,\gamma)\subseteq U$. Since each $G(\delta,j,\gamma)$
contains $(\delta,j)$, it remains to show that these sets are open.

Fix a successor ordinal $\gamma<\delta$ and let
$(\xi,k)\in G(\delta,j,\gamma)\cap(E^{\omega_2}_{\omega_1}\times\mathbb Z)$.
If $(\xi,k)=(\delta,j)$, then for every $\alpha\in\delta\setminus\gamma$, we have
$(\alpha,j+\rho_2(\alpha,\delta))\in G(\delta,j,\gamma)$ by
definition, so $\gamma$ witnesses the condition for openness at
$(\delta,j)$.

Otherwise, $\xi\in\delta\setminus\gamma$ and $k=j+\rho_2(\xi,\delta)$.
Since $\gamma$ is a successor ordinal and $\xi\in E^{\omega_2}_{\omega_1}$,
we have $\gamma<\xi$. Proposition~\ref{prop:walk-factor} gives
$\theta<\xi$ such that
$\rho_2(\alpha,\delta)=\rho_2(\xi,\delta)+\rho_2(\alpha,\xi)$
for every $\alpha\in\xi\setminus\theta$. Let $\gamma'=\max\{\gamma,\theta\}$.
Then $\gamma'<\xi$, and for every $\alpha\in\xi\setminus\gamma'$ we have
\[
 k+\rho_2(\alpha,\xi)
 =j+\rho_2(\xi,\delta)+\rho_2(\alpha,\xi)
 =j+\rho_2(\alpha,\delta).
\]
Since $\gamma\leq\gamma'\leq\alpha<\xi<\delta$, the point
$(\alpha,j+\rho_2(\alpha,\delta))$ belongs to $G(\delta,j,\gamma)$.
Thus $\gamma'$ witnesses the condition for openness at $(\xi,k)$.
It follows that $G(\delta,j,\gamma)$ is open. Therefore
$\mathcal B(\delta,j)$ is a local base at $(\delta,j)$.
\end{proof}

\begin{proposition}\label{prop:walk-space}
The space $X$ has the following properties.
\begin{enumerate}[label=(\roman*)]
  \item Each $X_{\leq\beta}$ is clopen in $X$.
  \item Each basic open set is clopen, so $X$ is zero-dimensional.
  \item $X$ is Hausdorff.
  \item $X$ is a $P$-space.
  \item Each $X_{\leq\beta}$ is Lindel\"of.
\end{enumerate}
\end{proposition}

\begin{proof}
\textbf{(i)} For each $(\eta,k)\in X_{\leq\beta}$, every basic neighborhood of
$(\eta,k)$ is contained in $X_{\leq\beta}$. Thus $X_{\leq\beta}$ is open.
If $(\eta,k)\notin X_{\leq\beta}$, then $\eta>\beta$. If
$\eta\notin E^{\omega_2}_{\omega_1}$, the open singleton $\{(\eta,k)\}$ is
disjoint from $X_{\leq\beta}$. Otherwise, $\eta$ is a limit ordinal, so
$\beta+1<\eta$ and $G(\eta,k,\beta+1)$ is disjoint from $X_{\leq\beta}$.
Thus $X_{\leq\beta}$ is also closed.

\textbf{(ii)} By Lemma~\ref{lem:topology}, it remains to show that each basic
open set is closed. Suppose first that $\delta\notin E^{\omega_2}_{\omega_1}$.
We must show that $\{(\delta,j)\}$ is closed. Fix $(\eta,k)\neq(\delta,j)$.
If $\eta>\delta$, the open set
$X_{>\delta}$ contains $(\eta,k)$ and misses $\{(\delta,j)\}$.
If $\eta<\delta$, then $(\eta,k)\in X_{\leq \eta}$ and $X_{\leq \eta}$ is disjoint from $\{(\delta,j)\}$.
Finally, if $\eta=\delta$, then $\{(\eta,k)\}$ is an open neighborhood of $(\eta,k)$ disjoint from $\{(\delta,j)\}$.

Suppose now that $\delta\in E^{\omega_2}_{\omega_1}$ and let $\gamma<\delta$
be a successor ordinal and $j\in \mathbb Z$. We must show that $G(\delta,j,\gamma)$ is closed.
Let $(\eta,k)\notin G(\delta,j,\gamma)$.
We shall exhibit an open neighborhood of $(\eta,k)$ disjoint from $G(\delta,j,\gamma)$.

If $\eta>\delta$, consider $X_{>\delta}$.
If $\eta<\gamma$, consider $X_{\leq\eta}$.
If $\eta\notin E^{\omega_2}_{\omega_1}$, consider $\{(\eta,k)\}$.
The only case remaining is when $\gamma\leq\eta\leq\delta$ and
$\eta\in E^{\omega_2}_{\omega_1}$. Since $\gamma$ is a successor ordinal,
$\gamma<\eta$. Choose a successor ordinal $\gamma'$ with
$\gamma\leq\gamma'<\eta$ such that, for every $\xi\in\eta\setminus\gamma'$,
\[
  \rho_2(\xi,\delta)=\rho_2(\eta,\delta)+\rho_2(\xi,\eta).
\]
Such a $\gamma'$ exists by Proposition~\ref{prop:walk-factor}.
Since $(\eta,k)\notin G(\delta,j,\gamma)$, we have
$k\neq j+\rho_2(\eta,\delta)$. Hence for every $\xi\in\eta\setminus\gamma'$,
\[
  k+\rho_2(\xi,\eta)
  \neq j+\rho_2(\eta,\delta)+\rho_2(\xi,\eta)
  =j+\rho_2(\xi,\delta).
\]
Thus $G(\eta,k,\gamma')$ is disjoint from $G(\delta,j,\gamma)$, since given $(\xi, k+\rho_2(\xi,\eta))\in G(\eta,k,\gamma')$, it is not of the form $(\xi,j+\rho_2(\xi,\delta))$.
It follows that $G(\delta,j,\gamma)$ is closed.

\textbf{(iii)} Let $(\delta_0,j_0)$ and $(\delta_1,j_1)$ be distinct points
of $X$. Without loss of generality, assume $\delta_0\leq\delta_1$. If
$\delta_0<\delta_1$, then $X_{\leq\delta_0}$ is a clopen set separating the two points. If $\delta_0=\delta_1$, then any basic neighborhood of $(\delta_0,j_0)$ is a clopen set separating it from $(\delta_1,j_1)$.

\textbf{(iv)} Let $\langle U_n:n<\omega\rangle$ be a sequence of open sets and let $W=\bigcap_{n\in\omega}U_n$. We show that $W$ is open.
Fix $(\delta,j)\in W$.

If $\delta\notin E^{\omega_2}_{\omega_1}$, then
$\{(\delta,j)\}$ is open and is contained in $W$. Otherwise, for each $n \in \omega$, let $\gamma_n<\delta$ be such that
$G(\delta,j,\gamma_n)\subseteq U_n$.
Let $\gamma=(\sup_{n<\omega}\gamma_n)+1$. Since $\cf(\delta)=\omega_1$, it follows that $\gamma<\delta$. Then
\[
  G(\delta,j,\gamma)\subseteq
  \bigcap_{n<\omega}G(\delta,j,\gamma_n)
  \subseteq\bigcap_{n<\omega}U_n=W.
\]
Thus $W$ is open.

\textbf{(v)} We proceed by induction on $\beta$.
$X_{\leq 0}$ is countable, and therefore Lindel\"of. At a successor stage $\beta+1$, notice that $X_{\leq\beta+1}=X_{\leq\beta}\cup(\{\beta+1\}\times\mathbb Z)$, and therefore is the union of two Lindel\"of spaces.
Now assume that $\beta$ is a limit ordinal and that $X_{\leq\xi}$ is Lindel\"of for every $\xi<\beta$.

If $\cf(\beta)=\omega$, then, by letting $(\xi_n:n<\omega)$ be a cofinal sequence in $\beta$, we have $X_{\leq\beta}=\bigcup_{n<\omega}X_{\leq\xi_n}\cup(\{\beta\}\times\mathbb Z)$, which is a countable union of Lindel\"of spaces.

Suppose $\cf(\beta)=\omega_1$ and let $\mathcal U$ be an open cover of
$X_{\leq\beta}$.
Since $(\beta, j)\in X_{\leq\beta}$ for each $j\in\mathbb Z$, there exists $U_j\in\mathcal U$ such that $(\beta, j)\in U_j$.
Since $U_j$ is open, choose a successor ordinal $\gamma_j<\beta$ such that $G(\beta,j,\gamma_j)\subseteq U_j$.
Then $\gamma=(\sup_{j\in\mathbb Z}\gamma_j)+1<\beta$. For every $\xi$ such that
$\gamma\leq\xi<\beta$ and every $k\in\mathbb Z$, the point $(\xi,k)$ is in
$G(\beta, j, \gamma_{j})\subseteq U_{j}$, where $j=k-\rho_2(\xi,\beta)$. Thus,
$[\gamma,\beta]\times\mathbb Z\subseteq\bigcup_{j\in\mathbb Z}U_j$.
By the inductive hypothesis, a countable
subcollection of $\mathcal U$ covers $X_{\leq\gamma}$, completing the proof.
\end{proof}

\begin{lemma}\label{lem:transport}
For any countable family $\mathcal F$ of closed subsets of $X$, there exist
$\gamma<\omega_2$ and a stationary set $E\subseteq E^{\omega_2}_{\omega_1}\setminus\gamma$
such that for all $F\in\mathcal F$, $\eta\in E$, $j\in\mathbb Z$ and $\xi\in \eta\setminus \gamma$, we have
\[
  (\xi,j)\in F\quad\Longrightarrow\quad(\eta,j-\rho_2(\xi,\eta))\in F.
\]
\end{lemma}

\begin{proof}
For each $\eta\in E^{\omega_2}_{\omega_1}$ and each
$(F,k)\in\mathcal F\times\mathbb Z$ with $(\eta,k)\notin F$, choose a
successor ordinal $\gamma_{\eta,F,k}<\eta$ such that
\[
  G(\eta,k,\gamma_{\eta,F,k})\cap F=\varnothing,
\]
which exists since
$\mathcal B(\eta,k)$ is a local base at $(\eta,k)$.
For each $\eta$, let
\[
\Gamma_\eta=\{\gamma_{\eta,F,k}:(F,k)\in\mathcal F\times\mathbb Z\text{ and }(\eta,k)\notin F\},
\] and put $h(\eta)=\sup(\Gamma_\eta)+1$. Since $\Gamma_\eta$ is countable and
$\cf(\eta)=\omega_1$, we have $h(\eta)<\eta$. By Fodor's lemma, there exist a stationary set
$E\subseteq E^{\omega_2}_{\omega_1}$ and a successor ordinal
$\gamma<\omega_2$ such that $h(\eta)=\gamma$ for every $\eta\in E$.
In particular, $\gamma<\eta$ for each $\eta\in E$. For every
$F\in\mathcal F$ and $k\in\mathbb Z$ with $(\eta,k)\notin F$, we have
\[
  G(\eta,k,\gamma)\subseteq G(\eta,k,\gamma_{\eta,F,k})\subseteq X\setminus F.
\]

Fix $F\in\mathcal F$, $\eta\in E$, $\gamma\leq\xi<\eta$, and
$j\in\mathbb Z$. Let $k=j-\rho_2(\xi,\eta)$ and suppose, proceeding by contrapositive, that $(\eta,k)\notin F$.
Since $\xi\in\eta\setminus\gamma$ and $k+\rho_2(\xi,\eta)=j$, we have
$(\xi,j)\in G(\eta,k,\gamma)\subseteq X\setminus F$, so $(\xi,j)\notin F$.
\end{proof}

\begin{lemma}\label{lem:walk-equal-length}
Let $E\subseteq\omega_2$ be unbounded.
There exists a positive integer $d$ such that for every $\theta<\omega_2$
there exist $\alpha,\beta,\gamma\in E$ with $\theta<\alpha<\beta<\gamma$,
$\rho_2(\alpha,\beta)=\rho_2(\alpha,\gamma)$, and $\rho_2(\beta,\gamma)=d$.
\end{lemma}

\begin{proof}
Suppose that no positive integer $d$ works for every $\theta<\omega_2$.
For each $d\geq 1$, choose $\theta_d<\omega_2$ so that no triple
$\theta_d<\alpha<\beta<\gamma$ in $E$ satisfies both
$\rho_2(\alpha,\beta)=\rho_2(\alpha,\gamma)$ and $\rho_2(\beta,\gamma)=d$.
By the regularity of $\omega_2$, we have
$\theta_*=\sup_{d\geq 1}\theta_d<\omega_2$.

Fix any $\alpha_*\in E$ above $\theta_*$. There exist $\omega_2$ many
members of $E$ above $\alpha_*$, and $\rho_2(\alpha_*,\cdot)$ takes
values in $\omega$. Thus we can choose $\beta_*, \gamma_*\in E$ such that $\alpha_*<\beta_*<\gamma_*$ and $\rho_2(\alpha_*,\beta_*)=\rho_2(\alpha_*,\gamma_*)$.
Let $d_*=\rho_2(\beta_*,\gamma_*)>0$. Since
$\theta_{d_*}\leq\theta_*<\alpha_*$, the triple
$(\alpha_*,\beta_*,\gamma_*)$ contradicts the choice of $\theta_{d_*}$.
\end{proof}

\begin{lemma}\label{lem:walk-finite-bound}
There exists $N\in\omega$ such that every collection
$\mathcal F$ of pairwise disjoint closed subsets of $X$ with $|F|=\omega_2$ for every
$F\in\mathcal F$ satisfies $|\mathcal F|\leq N$.
\end{lemma}

\begin{proof}
Suppose otherwise. For each positive integer $n$, fix a collection $\mathcal F_n$ of $n$ pairwise disjoint closed subsets of $X$ each of size $\omega_2$. Apply
Lemma~\ref{lem:transport} to the countable family
$\mathcal F=\bigcup_{n\geq 1}\mathcal F_n$ and fix the resulting
$\gamma$ and $E$.

Since $E$ is stationary, $E$ is unbounded. Apply
Lemma~\ref{lem:walk-equal-length} to $E$ and fix the resulting $d$.
For each $F\in\mathcal F_{d+1}$, since $F$ has size $\omega_2$, choose
$(\xi_F,j_F)\in F$ with $\xi_F\geq\gamma$. Choose $\eta_0\in E$ greater than
every $\xi_F$. By Lemma~\ref{lem:transport}, each $F\in\mathcal F_{d+1}$
contains the point $x_F = (\eta_0,j_F-\rho_2(\xi_F,\eta_0))$.

By the pigeonhole principle, there are distinct $H,K\in\mathcal F_{d+1}$
such that the second coordinates $h_0$ and $k_0$ of $x_H$ and $x_K$,
respectively, are congruent modulo $d$. If $h_0=k_0$, then
$x_H=x_K\in H\cap K$, a contradiction. Interchanging $H$ and $K$ if
necessary, we may assume $h_0>k_0$. Thus $h_0-k_0=md$ for some positive
integer $m$.

Fix $x_H$ and $x_K$ as above. We construct inductively $(\eta_i,h_i)\in H$ and $(\eta_i,k_i)\in K$ for $i\leq m$ satisfying the following conditions:
\begin{enumerate}[label=(\roman*)]
  \item $(\eta_0,h_0)=x_H$ and $(\eta_0,k_0)=x_K$;
  \item $\eta_i\in E$;
  \item $h_i-k_i=(m-i)d$;
  \item $\gamma\leq\eta_i<\eta_{i+1}$ for $i<m$;
  \item for each $i<m$, there exists $r\in\omega$ such that, for every
    $F\in\mathcal F$ and $t\in\mathbb Z$,
    \[
      (\eta_i,t)\in F\quad\Longrightarrow\quad
      \{(\eta_{i+1},t-r),(\eta_{i+1},t-r-d)\}\subseteq F.
    \]
\end{enumerate}
For $i=0$ notice that $h_0-k_0=md=(m-0)d$ by the choice of $x_H$ and $x_K$, and that $\gamma\leq\eta_0$ since $\gamma\leq\xi_H<\eta_0$. 

Suppose the points have been constructed for all $i\leq j$, where $j<m$.
Applying Lemma~\ref{lem:walk-equal-length}, choose
$\alpha_{j+1}<\beta_{j+1}<\gamma_{j+1}$ in $E$ with $\eta_j<\alpha_{j+1}$,
$\rho_2(\alpha_{j+1},\beta_{j+1})=\rho_2(\alpha_{j+1},\gamma_{j+1})$,
and $\rho_2(\beta_{j+1},\gamma_{j+1})=d$.
Put $\eta_{j+1}=\gamma_{j+1}$ and
$r_j=\rho_2(\eta_j,\alpha_{j+1})+\rho_2(\alpha_{j+1},\gamma_{j+1})$.
For $F\in\mathcal F$ and $(\eta_j,t)\in F$, apply Lemma~\ref{lem:transport}
along $\eta_j,\alpha_{j+1},\gamma_{j+1}$ and along
$\eta_j,\alpha_{j+1},\beta_{j+1},\gamma_{j+1}$. This gives
$(\eta_{j+1},t-r_j)\in F$ and $(\eta_{j+1},t-r_j-d)\in F$,
respectively, establishing (v) for $i=j$.

Take $h_{j+1}=h_j-r_j-d$ and $k_{j+1}=k_j-r_j$.
By (v), $(\eta_{j+1},h_{j+1})\in H$ and $(\eta_{j+1},k_{j+1})\in K$.
We have $\eta_j<\eta_{j+1}$ and
\[
  h_{j+1}-k_{j+1}=h_j-k_j-d=(m-(j+1))d.
\]
At $i=m$ we have $(\eta_m,h_m)=(\eta_m,k_m)$, contradicting $H\cap K=\varnothing$.
\end{proof}

\begin{lemma}\label{lem:walk-subspace}
There exists a closed subspace $Y$ of $X$ of size $\omega_2$ such that
no two disjoint closed subsets of $Y$ both have size $\omega_2$.
\end{lemma}

\begin{proof}
By Lemma~\ref{lem:walk-finite-bound}, we may fix a pairwise disjoint
family $\mathcal A$ of closed subsets of $X$ of size $\omega_2$ with the
largest possible number of members. Since $X$ itself is closed and has
size $\omega_2$, the family $\mathcal A$ is nonempty.
Choose $Y\in\mathcal A$. If $Y$ had two disjoint closed subsets
$H,K$ of size $\omega_2$, then $H$ and $K$ would also be closed in $X$. Replacing $Y$ in $\mathcal A$ by $H$ and $K$ would produce a larger family, a contradiction.
\end{proof}

For the remainder of this section, fix a subspace $Y$ as in
Lemma~\ref{lem:walk-subspace}. By Proposition~\ref{prop:walk-space},
$Y$ is a Hausdorff $P$-space with a clopen base. For each
$\beta<\omega_2$, write $Y_{\leq\beta}=Y\cap X_{\leq\beta}$. This is
clopen in $Y$ and has size at most $\omega_1$. It is Lindel\"of by
Proposition~\ref{prop:walk-space}, since $Y$ is closed in $X$.

\begin{lemma}\label{lem:walk-metric-constancy}
Let $F$ be closed in $Y$, let $M$ be a nonempty metrizable space, and
let $f:F\to M$ be continuous. Then there exists $\beta<\omega_2$ such that $f|_{(F\setminus Y_{\leq\beta})}$ is constant.
\end{lemma}

\begin{proof}
If $|F|<\omega_2$, then $\pi_1[F]$ is bounded in $\omega_2$. Choose $\beta<\omega_2$ such that 
$F\subseteq Y_{\leq\beta}$. Then $F\setminus Y_{\leq\beta}=\varnothing$, so the restriction is vacuously constant.

Now suppose that $|F|=\omega_2$. Fix a metric $d$ inducing the topology of $M$. For each $t\in M$, the fiber
\[
  f^{-1}[\{t\}]=\bigcap_{n\geq 1} f^{-1}[B_d(t,1/n)]
\]
is open in $F$ because $F$ is a $P$-space since it is a subspace of a $P$-space. The fiber is also closed since $\{t\}$ is closed in $M$ and $f$ is continuous. In particular, every union of fibers is clopen in $F$ and hence closed in $Y$.

Suppose towards a contradiction that every fiber has size less than $\omega_2$. By regularity, since $F$ has size $\omega_2$, there must be exactly $\omega_2$ nonempty fibers. Partition them into two families of size $\omega_2$. The union of each family is closed in $Y$ and has size $\omega_2$,
since it contains at least one point from each of $\omega_2$ disjoint
fibers. The two unions are disjoint, contrary to the choice of $Y$.

We may fix $m\in M$ with $|f^{-1}[\{m\}]|=\omega_2$. The set
$F\setminus f^{-1}[\{m\}]$ is closed in $Y$ and disjoint from this fiber. By the choice of $Y$, $F\setminus f^{-1}[\{m\}]$ has size less than $\omega_2$. Choose $\beta<\omega_2$ with $F\setminus f^{-1}[\{m\}]\subseteq Y_{\leq\beta}$. It follows that $f(x)=m$ for every $x\in F\setminus Y_{\leq\beta}$.
\end{proof}

\begin{proposition}\label{prop:walk-metric-extension}
Every continuous map from a closed subspace of $Y$ to a nonempty
metrizable space extends continuously over $Y$.
\end{proposition}

\begin{proof}
Let $F$ be closed in $Y$, let $M$ be a nonempty metrizable space, and
let $f:F\to M$ be continuous. By Lemma~\ref{lem:walk-metric-constancy},
fix $\beta<\omega_2$ and $m\in M$ such that $f(x)=m$ for every
$x\in F\setminus Y_{\leq\beta}$. Consider the following collection of open sets.
\[\mathcal U = \{U \subseteq Y_{\leq\beta} : U \text{ is open and } |f[U \cap F]| \leq 1\}.\] 
The collection $\mathcal U$ covers $Y_{\leq\beta}$. Indeed, each point outside $F$ lies
in the open set $Y_{\leq\beta}\setminus F$. At a point
$x\in F\cap Y_{\leq\beta}$, $f^{-1}[\{f(x)\}]$ is open in $F$, since
$\{f(x)\}$ is a $G_\delta$ set in the metrizable space $M$ and its preimage
under $f$ is a $G_\delta$ set in the $P$-space $F$. Thus
$f^{-1}[\{f(x)\}]\cap Y_{\leq\beta}$ is the intersection of $F$ with an
open set of $Y_{\leq\beta}$.

Since $Y_{\leq\beta}$ is Lindel\"of and has a clopen base, choose a
cover $\langle U_n:n<\tau\rangle$ of $Y_{\leq\beta}$ by clopen members of
$\mathcal U$, with $\tau\leq\omega$. For each $n<\tau$, put
\[
  V_n=U_n\setminus\bigcup_{i<n}U_i.
\]
Each $V_n$ is clopen since $n$ is finite, and the nonempty sets $V_n$
form a clopen partition $\mathcal P$ of $Y_{\leq\beta}$ refining $\mathcal U$.
For each $P\in\mathcal P$ meeting $F$, let $m_P$ be the unique value of
$f$ on $P\cap F$.

Define $g:Y\to M$ by
\[
  g(x)=
  \begin{cases}
    m_P & \text{if } x\in P\text{ for some }P\in\mathcal P
           \text{ with }P\cap F\ne\varnothing,\\
    m & \text{otherwise}.
  \end{cases}
\]
The sets in $\mathcal P$ and the complement of $Y_{\leq\beta}$ are
clopen in $Y$. The map $g$ is constant on each of these pieces and
hence is continuous. If $x\in F\cap Y_{\leq\beta}$, the piece $P$
containing $x$ meets $F$ and $g(x)=m_P=f(x)$. If
$x\in F\setminus Y_{\leq\beta}$, then $g(x)=m=f(x)$. Thus $g$ extends
$f$.
\end{proof}

\begin{lemma}\label{lem:walk-unbounded-fibers}
There exists a stationary set $S\subseteq E^{\omega_2}_{\omega_1}$
such that $\{j\in\mathbb Z:(\eta,j)\in Y\}$ has no lower bound in
$\mathbb Z$ for every $\eta\in S$.
\end{lemma}

\begin{proof}
Apply Lemma~\ref{lem:transport} to the collection of closed sets $\{Y\}$ and let $\gamma$ and $E$ be as in its conclusion. Choose $(\xi_0,j_0)\in Y$ with $\xi_0\geq\gamma$. Let
\[
  S=E\cap\operatorname{acc}(E)\setminus(\xi_0+1),
\]
where $\operatorname{acc}(E)$ denotes the set of limit points of $E$
in $\omega_2$. Since $E$ is unbounded, $\operatorname{acc}(E)$ is a
club in $\omega_2$. Thus $S$ is stationary.

Fix $\eta\in S$ and a positive integer $r$. Since $E\cap\eta$ is
cofinal in $\eta$ and $\xi_0<\eta$, choose a sequence of ordinals
$\xi_0<\xi_1<\cdots<\xi_r=\eta$ with $\xi_i\in E$ for $1\leq i\leq r$.
For each $i<r$, set
\[
  j_{i+1}=j_i-\rho_2(\xi_i,\xi_{i+1}).
\]
Since $\gamma\leq\xi_i<\xi_{i+1}$ and $\xi_{i+1}\in E$ for all $i<r$,
successive applications of Lemma~\ref{lem:transport} show that
$(\xi_i,j_i)\in Y$ for every $i\leq r$. Also,
$\rho_2(\xi_i,\xi_{i+1})\geq 1$ for each $i<r$, so
\[
  j_r=j_0-\sum_{i<r}\rho_2(\xi_i,\xi_{i+1})\leq j_0-r.
\]
For every negative integer $-n$, by taking $r=\max\{1,j_0 + n + 1\}$, we have that $(\xi_r,j_r)\in Y$ and $j_r\leq -n$. Thus $\{j\in\mathbb Z:(\eta,j)\in Y\}$ has no lower bound in $\mathbb Z$.
\end{proof}

\begin{proposition}\label{prop:walk-open-cover}
The sets $W_n=\{(\xi,j)\in Y:j\geq -n\}$, for $n\in\omega$, form an
increasing open cover of $Y$ with no point-finite open refinement.
\end{proposition}

\begin{proof}
If $(\xi,j)\in W_n$, we have that $j\geq -n$. By definition~\ref{def:space-omega-2}, every element of a basic neighborhood of $(\xi,j)$
has height at least $j$. Therefore the intersection of said neighborhood with $Y$ is contained in $W_n$. Thus $W_n$ is open in $Y$. 
The sequence $\langle W_n:n\in\omega\rangle$
is increasing and covers $Y$, since 
$\mathbb{Z} = \bigcup_{n\in\omega}([-n,\infty)\cap\mathbb{Z})$.

Fix a stationary set $S$ as in Lemma~\ref{lem:walk-unbounded-fibers}.
For every $n\in\omega$ and $\eta\in S$, there is a point $(\eta,j)\in Y$
with $j<-n$. Thus $\pi_1[Y\setminus W_n]$ contains $S$ and is unbounded
in $\omega_2$. Now, $Y\setminus W_n$
is a closed subset of $Y$ of size $\omega_2$.

Suppose the cover has a point-finite open refinement. By
Proposition~\ref{prop:closed-refinement}, there are closed subsets
$P_n$ of $Y$ with $P_n\subseteq W_n$ for all $n\in\omega$ and
$Y=\bigcup_{n\in\omega}P_n$. For each $n\in\omega$, $P_n$ is disjoint
from the closed set $Y\setminus W_n$ of size $\omega_2$, so
$|P_n|<\omega_2$ by the choice of $Y$. Therefore, by regularity,
$\left|Y\right| = \left|\bigcup_{n\in\omega}P_n\right|<\omega_2$, contrary to
$|Y|=\omega_2$.
\end{proof}

\begin{proposition}\label{prop:walk-nonnormal-square}
The space $Y^2$ is not normal.
\end{proposition}

\begin{proof}
Let $\Delta=\{(x,x):x\in Y\}$ and
\[
  R=\{(x,y)\in Y^2:\pi_1(x)=\pi_1(y)\text{ and }x\ne y\}.
\]
The diagonal $\Delta$ is closed since $Y$ is Hausdorff. To see that $R$
is closed, fix $(x,y)\in Y^2\setminus R$. If $\pi_1(x)\ne \pi_1(y)$, suppose without loss of generality that $\pi_1(x)<\pi_1(y)$. Let
$\beta=\pi_1(x)$. Then $Y_{\leq\beta}\times(Y\setminus Y_{\leq\beta})$
is an open neighborhood of $(x,y)$ disjoint from $R$. In the remaining
case we have $x=y$. Let $U$ be a basic open neighborhood of $x$ in $X$.
By Definition~\ref{def:space-omega-2}, $U$ contains at most one point with
each first coordinate. Thus $(U\cap Y)^2$ is an open neighborhood of
$(x,x)$ in $Y^2$ disjoint from $R$.

Suppose that $Y^2$ is normal. By Urysohn's lemma, there exists a
continuous map $u:Y^2\to[0,1]$ with $u|_\Delta=0$ and $u|_R=1$.
For each $x\in Y$, let $i_x:Y\rightarrow Y^2$ be the inclusion $i_x(z) = (x,z)$. The map $u\circ i_x: Y \to [0,1]$ is continuous.
Apply Lemma~\ref{lem:walk-metric-constancy} to the map $u\circ i_x$ to obtain $\alpha_x<\omega_2$ and $m_x \in [0,1]$ such that $u(x,z)=m_x$ for every $z\in Y\setminus Y_{\leq\alpha_x}$. For each $\xi<\omega_2$, let
\[
  f(\xi)=\sup\{\alpha_x+1:x\in Y,\ \pi_1(x)=\xi\}.
\]
Since $\pi_1^{-1}[\{\xi\}] \subseteq \{\xi\}\times \mathbb Z$, it is countable and
$f(\xi)<\omega_2$. Let
\[
  C_f=\{\delta<\omega_2:\delta\text{ is a limit ordinal and }
  f[\delta]\subseteq\delta\}.
\]
The set $C_f$ is closed since a limit of ordinals closed under $f$
is again closed under $f$. To see that it is unbounded, start
above any given ordinal and choose a strictly increasing sequence
$\langle\delta_n:n<\omega\rangle$ with
$f[\delta_n]\subseteq\delta_{n+1}$ for each $n<\omega$. Each such
choice is possible by regularity. The supremum of the sequence belongs
to $C_f$ and is below $\omega_2$.

Take $S$ as in Lemma~\ref{lem:walk-unbounded-fibers}. Since both
$\operatorname{acc}(S)$ and $C_f$ are club, choose
$\delta\in S\cap\operatorname{acc}(S)\cap C_f$. For each
$\xi\in S\cap\delta$, choose $x_\xi=(\xi,j_\xi)\in Y$. The values
$j_\xi-\rho_2(\xi,\delta)$ lie in $\mathbb Z$. Since
$S\cap\delta$ is cofinal in $\delta$ and $\cf(\delta)=\omega_1$,
we can fix $k\in\mathbb Z$ such that the set
$A = \{\xi \in S \cap \delta : j_\xi - \rho_2(\xi,\delta) = k\}\subseteq S\cap\delta$ is cofinal in $\delta$. Thus
\[
  j_\xi=k+\rho_2(\xi,\delta)\qquad(\forall\xi\in A).
\]
Let $p=(\delta,k)$. For every basic neighborhood $G(\delta,k,\gamma)$
of $p$, choose $\xi\in A$ with $\xi\geq\gamma$. Then
$x_\xi=(\xi,k+\rho_2(\xi,\delta))\in G(\delta,k,\gamma)$. Thus $p$
belongs to the closure in $X$ of $\{x_\xi:\xi\in A\}$, and hence
$p\in Y$ since $Y$ is closed in $X$. Since $\delta\in S$, there exists $b < k$ such that
$q=(\delta,b)\in Y$.

For each $\xi\in A$, we have $\alpha_{x_\xi}<f(\xi)<\delta$ by the
definition of $f$ and the choice of $\delta$. Thus $p,q\in
Y\setminus Y_{\leq \alpha_{x_\xi}}$, so $u(x_\xi,p)=u(x_\xi,q)$. It follows
that
\[
  H:=\{x\in Y:u(x,p)=u(x,q)\}\supseteq\{x_\xi:\xi\in A\}.
\] Since $u$ is continuous, $H$ is closed in $Y$, so we have $p\in H$. But $(p,p)\in\Delta$ and $(p,q)\in R$,
so $u(p,p)=0$ and $u(p,q)=1$, a contradiction.
\end{proof}

\begin{proposition}\label{prop:walk-character}
The space $Y$ has character $\aleph_1$.
\end{proposition}

\begin{proof}
By Lemma~\ref{lem:topology}, if $(\delta,j)\in Y$ and
$\cf(\delta)\ne\omega_1$, then $(\delta,j)$ is isolated. If
$\cf(\delta)=\omega_1$, choose a cofinal sequence of length $\omega_1$
in $\delta$. Taking $\gamma$ to be the successor of each term gives
a local base of sets $Y\cap G(\delta,j,\gamma)$. Thus
$\chi(Y)\leq\aleph_1$.

By Proposition~\ref{prop:walk-open-cover}, $Y$ fails to be countably
metacompact and hence has a non-isolated point. In the Hausdorff
$P$-space $Y$, the intersection of a countable
local base is an open singleton. The non-isolated point therefore has
uncountable character, and $\chi(Y)=\aleph_1$.
\end{proof}

Now we are ready to prove the main theorem of this section.

\begin{proof}[Proof of Theorem~\ref{thm:main}]
By Lemma~\ref{lem:walk-subspace}, $Y$ has cardinality $\aleph_2$ and any
two closed subsets of $Y$ of that cardinality intersect. By
Proposition~\ref{prop:walk-space}, $Y$ is a Hausdorff $P$-space.
Each basic neighborhood of $(\beta,j)$ in $Y$ is closed in the Lindel\"of
subspace $X_{\leq\beta}\cap Y$ of $Y$, so $Y$ is locally Lindel\"of.
By Proposition~\ref{prop:walk-character}, $\chi(Y)=\aleph_1$.
By Proposition~\ref{prop:walk-metric-extension}, every continuous map from a
closed subspace of $Y$ into a nonempty metrizable space extends over $Y$.
By Proposition~\ref{prop:chang}, $Y$ is collectionwise ultranormal.
By Proposition~\ref{prop:walk-open-cover}, $Y$ is not countably
metacompact, as witnessed by an increasing countable open cover with
no point-finite open refinement.
Finally, by
Proposition~\ref{prop:walk-nonnormal-square}, $Y^2$ is not
normal.
\end{proof}

As a corollary of the construction, we answer a question from Fremlin \cite[Problem FG]{FremlinProblems},
asking whether every Baire probability measure in a normal space can be extended to a Borel measure.

\begin{proposition}\label{prop:walk-borel}
Every subset of $Y$ is Borel.
\end{proposition}

\begin{proof}
For each $j\in\mathbb Z$, the set $V_j=\{(\xi,k)\in Y:k\geq j\}$ is open
by Definition~\ref{def:space-omega-2}. Thus $L_j=V_j\setminus V_{j+1}$
is Borel. Each basic neighborhood of $(\xi,j)\in L_j$ meets $L_j$ only
at $(\xi,j)$, so $L_j$ is discrete. Every subset of $L_j$ is therefore
the intersection of $L_j$ with an open subset of $Y$, and is Borel in
$Y$. For every $A\subseteq Y$, the equality
$A=\bigcup_{j\in\mathbb Z}(A\cap L_j)$ expresses $A$ as a countable
union of Borel sets.
Thus, $A$ is Borel in $Y$.
\end{proof}

\begin{corollary}\label{cor:walk-baire-extension}
The space $Y$ from Theorem~\ref{thm:main} admits a
Baire probability measure with no Borel extension.
\end{corollary}

\begin{proof}
Since $Y$ is a $P$-space, its zero sets are exactly its clopen sets, and the
clopen sets form the Baire $\sigma$-algebra. Since
$Y\subseteq\omega_2\times\mathbb Z$ and $\omega_2$ is regular, a subset
$A\subseteq Y$ has cardinality $\aleph_2$ if and only if $\pi_1[A]$ is
unbounded in $\omega_2$. For each clopen $A\subseteq Y$, set
\[
  \mu(A)=\begin{cases}
    1, & \text{if } \pi_1[A] \text{ is unbounded in } \omega_2,\\
    0, & \text{otherwise}.
  \end{cases}
\]
Let $(A_n)_{n<\omega}$ be a pairwise disjoint sequence of clopen subsets of
$Y$. By Lemma~\ref{lem:walk-subspace}, $|\{n<\omega:\mu(A_n)=1\}|\leq 1$.
Since $\operatorname{cf}(\omega_2)>\omega$ and
$\pi_1[\bigcup_{n<\omega}A_n]=\bigcup_{n<\omega}\pi_1[A_n]$, we have
\[
  \mu\Bigl(\bigcup_{n<\omega}A_n\Bigr)
  =\sup_{n<\omega}\mu(A_n)
  =\sum_{n<\omega}\mu(A_n).
\]
Also, $\mu(Y)=1$ since $|Y|=\aleph_2$.

Suppose that $\bar\mu$ is a Borel extension of $\mu$. By
Proposition~\ref{prop:walk-borel}, $\bar\mu$ is defined on $\mathcal P(Y)$.
The measure $\bar\mu$ vanishes on singletons since each $(\beta,j)\in Y$ belongs to the
clopen null set $Y_{\leq\beta}$.
However, the least
cardinal carrying a countably additive probability measure on its power
set that vanishes on singletons is weakly inaccessible
\cite[Corollaries~10.7 and~10.15]{Jech}. This contradicts $|Y|=\aleph_2$.
\end{proof}

\section{Conclusion}
\label{sec:conclusion}

We conclude this paper by discussing its implications for open problems posed in the literature.

\begin{problem}[{\cite[Problem~8]{HrusakMoore}}]
Does $\ZFC$ imply that there is a Dowker space of cardinality $\aleph_1$?
\end{problem}

\begin{proof}[Partial answer]
Theorems~\ref{thm:hfd-dowker} and~\ref{thm:add-dowker} give such a space
under $\mathrm{HFD}_w$ and under $\add(\M)=\aleph_1$, respectively.
The construction in $\ZFC$ gives $Y$ of cardinality $\aleph_2$.
The question about the existence of a Dowker space of cardinality $\aleph_1$ in $\ZFC$ remains open.
\end{proof}
The question above also
appears in \cite[Conjecture~4]{RudinConjectures} and \cite[Problem~1]{SzeptyckiSmallDowker}.

\begin{problem}[{\cite[Problem~12]{SzeptyckiSmallDowker}}]
Is there a Dowker space of cardinality at most $\mathfrak p$?
\end{problem}

\begin{proof}[Partial answer]
Theorems~\ref{thm:main} and~\ref{thm:add-dowker} give an affirmative answer if
$\mathfrak p\geq\aleph_2$ or if $\add(\M)=\aleph_1$, respectively.
The case $\mathfrak p=\aleph_1<\add(\M)$ remains open.
\end{proof}

Recall that a Baire probability measure on a topological space is a
probability measure on the $\sigma$-algebra generated by its zero sets.

\begin{problem}[{\cite[Problem~FG]{FremlinProblems}}]
Is it consistent that every Baire probability measure on a normal Hausdorff
space admits a Borel extension?
\end{problem}

\begin{proof}[Answer]
Corollary~\ref{cor:walk-baire-extension} gives a negative answer in $\ZFC$.
\end{proof}

\begin{problem}[{\cite[Problem~48]{WatsonWishes} and \cite[Problem~17]{KojmanShelah}}]
Does $\ZFC$ imply that there is a Dowker space of cardinality less than
$\aleph_\omega$? Is $\aleph_{\omega+1}$ the least cardinal at which $\ZFC$
proves the existence of a Dowker space?
\end{problem}

\begin{proof}[Answer]
Theorem~\ref{thm:main} gives a Dowker space of cardinality $\aleph_2$ in
$\ZFC$. This answers the first question affirmatively and the second
negatively.
\end{proof}

\begin{problem}[{\cite[Open Problem~2.3.13]{DSoukupModern}}]
Does $\ZFC$ imply that there is a Dowker space of character $\aleph_1$?
\end{problem}

\begin{proof}[Answer]
Theorem~\ref{thm:main} gives such a space.
\end{proof}

\begin{problem}[{\cite[Problem~1]{NyikosTestSpace} and
  \cite[Problem~10]{SzeptyckiSmallDowker}}]\hfill
\begin{enumerate}[label=(\roman*)]
  \item Does $\mathrm{MA}(\aleph_1)$ imply that every normal space of
    cardinality $\aleph_1$ is countably metacompact?
  \item Does $\mathrm{MA}+\neg\mathrm{CH}$ imply that there are no Dowker
    spaces of cardinality $\aleph_1$?
\end{enumerate}
\end{problem}

Question (ii) also appears in \cite[p.~351]{HernandezSzeptycki}.

\begin{proof}[Answer]
In every normal space, countable metacompactness is equivalent to countable
paracompactness \cite[Theorem~2]{Dowker}. Since $\mathrm{MA}+\neg\mathrm{CH}$
implies $\mathrm{MA}(\aleph_1)$, Theorem~\ref{thm:MA-dowker} gives a
negative answer to questions (i) and (ii).
\end{proof}

In \cite[p.~351]{HernandezSzeptycki}, it is also asked whether $\mathrm{PFA}$ implies that there are no
Dowker spaces of cardinality $\aleph_1$.
This question remains open.

\subsection*{Acknowledgements}
This study was financed, in part, by the S\~ao Paulo Research Foundation
(FAPESP), Brasil. Process Number \#2025/07302-0.

\subsection*{Declaration of AI Assistance}
The main results presented in this paper had the first draft of their proofs generated by OpenAI's GPT-6.2 Astra. The authors reviewed and verified the correctness of these proofs, rewriting them as necessary to ensure their accuracy, style and clarity. OpenAI's GPT-6.2 aided the authors with subsequent revisions of the proofs, grammar, LaTeX formatting and bibliographic research.
\bibliographystyle{plainurl}
\bibliography{references}

\end{document}